\documentclass[11pt]{article}
\usepackage[a4paper,margin=22mm]{geometry}
\usepackage{amsmath, amssymb, amsthm, mathtools, booktabs, microtype, tikz}
\usetikzlibrary{arrows.meta}
\definecolor{geomteal}{HTML}{126D70}
\definecolor{geomrust}{HTML}{A64727}
\usepackage[hidelinks]{hyperref}

\usepackage{listings}
\usepackage{xcolor}

\definecolor{codegreen}{rgb}{0,0.6,0}
\definecolor{codegray}{rgb}{0.5,0.5,0.5}
\definecolor{codepurple}{rgb}{0.58,0,0.82}
\definecolor{backcolour}{rgb}{0.95,0.95,0.92}

\lstdefinestyle{pythonstyle}{
    backgroundcolor=\color{backcolour},   
    commentstyle=\color{codegreen},
    keywordstyle=\color{magenta},
    numberstyle=\tiny\color{codegray},
    stringstyle=\color{codepurple},
    basicstyle=\ttfamily\footnotesize,
    breakatwhitespace=false,         
    breaklines=true,                 
    captionpos=b,                    
    keepspaces=true,                 
    numbers=left,                    
    numbersep=5pt,                  
    showspaces=false,                
    showstringspaces=false,
    showtabs=false,                  
    tabsize=4,
    language=Python
}
\newtheorem{theo}{Theorem}[section]
\newtheorem{pro}[theo]{Proposition}
\newtheorem{lemma}[theo]{Lemma}
\newtheorem{coro}[theo]{Corollary}
\newtheorem{rem}[theo]{Remark}
\newtheorem{ex}[theo]{Example}

\newcommand{\R}{\mbox{$\mathbb{R}$}}
\newcommand{\E}{\mathbb E}

\newcommand{\F}{\mathcal F}

\newcommand{\dd}{\,\mathrm d}

\title{Extremal Values for Spearman's $\rho$ in Ratio-Type  Separable Copulas}

\author{Farid El Ktaibi\footnote{Zayed University, Abu Dhabi, UAE. Email: farid.elktaibi@zu.ac.ae} \and Alessandro Portaluri\footnote{Università degli Studi di Torino, Turin, Italy. Email: alessandro.portaluri@unito.it}
\and Nicola Sottocornola\footnote{New York University Abu Dhabi, Abu Dhabi, UAE. Email: ns6159@nyu.edu}}
\date{\today}

\begin{document}
\maketitle
\begin{abstract}
We study the extremal values of Spearman's rank correlation coefficient $\rho$ for bivariate separable ratio-type copulas,
\[
C_\theta(u,v) = \frac{uv}{1 - \theta f(u)g(v)}, \qquad (u,v)\in[0,1]^2,\ \theta\in\R,
\]
with nonincreasing generators $f, g \in C^1([0,1])$ satisfying $f(0)=g(0)=1$ and $f(1)=g(1)=0$. For positive dependence ($\theta > 0$, class $\F_+$), we derive a dilogarithm upper bound from an explicit generator and parameter envelope in the uniform closure $\overline{\F_+}$, showing that $\sup_{\F_+} \rho = \rho^* = 0.77839678\ldots$ (attained when finitely many nondifferentiability points are allowed), well beyond the Ali--Mikhail--Haq range.

For negative dependence ($\theta = -\lambda < 0$, class $\F_-$), we analyze $\rho_* = \inf_{\F_-} \rho$ and subclasses $\F_k$ with corner density $C_{uv}(1,1)=1-k$ ($0 \le k \le 1$). On $\F_1$, we obtain the exact infimum $\rho_0 = 3(1-\pi^2/8) = -0.70110165\dots$, unique uniform limit $H_1(u,v) = (uv)^2/[uv+(1-u)(1-v)]$, and a convergence bound, then prove analytically that $\rho_* < \rho_0$. Rank-one and Cauchy determinants prevent any $C \in \overline{\F_-}$ from matching the Fr\'echet--Hoeffding lower bound $W$ on four vertices of a nondegenerate axis-parallel rectangle in $\{u+v>1\}$, giving zero contact measure there and $\rho_* > -1$. Integrating this identity yields the universal bound $\rho_* \ge -1 + 432688375/5025836184 = -0.91390718\dots$ (even for asymmetric generators), while a degree-$8$ Bernstein rational construction with an exact subdivision certificate gives $\rho_* \le -0.7543069$, placing $-0.91390719 < \rho_* < -0.75430690$. Finally, $\rho_*$ is unattained in $\F_-$ and equals the infimum over copulas with strictly decreasing rational-polynomial generators and strictly positive density.
\end{abstract}

\noindent\textbf{2020 Mathematics Subject Classification.}
Primary 62H05; Secondary 62H20, 60E05.
\par\smallskip
\noindent\textbf{Keywords.}
Ratio-type copulas; Spearman's rho; positive and negative dependence;
extremal bounds; nonattainment; Bernstein polynomials.


\section{Introduction}


Copulas provide a fundamental framework for modeling the dependence structure of multivariate random vectors independently of their marginal distributions~\cite{nelsen1999,joe2014}. Formally, a bivariate copula \(C(u, v)\) is a function that maps the unit square \(S = [0, 1]^2\) to \(I = [0, 1]\), satisfying the following conditions:
\begin{enumerate}
    \item \(C(u, 0) = C(0, v) = 0\) for all \((u, v) \in S\),
    \item \(C(u, 1) = u\) and \(C(1, v) = v\) for all \(u, v \in I\),
    \item For any \((u_1, v_1), (u_2, v_2) \in S\) such that \(u_1 \leq u_2\) and \(v_1 \leq v_2\),
    \begin{equation}\label{eq_C}
    C(u_2, v_2) - C(u_2, v_1) - C(u_1, v_2) + C(u_1, v_1) \geq 0.
    \end{equation}
\end{enumerate}
Every bivariate copula is bounded pointwise by the Fr\'echet--Hoeffding bounds $W(u,v) = \max(u+v-1,0)$ and $M(u,v) = \min(u,v)$, which correspond respectively to countermonotonicity and comonotonicity, while the product copula $\Pi(u,v) = uv$ represents independence~\cite{nelsen1999,joe2014}. Because copulas are invariant under strictly increasing marginal transformations, they naturally determine scale-free nonparametric measures of dependence~\cite{schweizer1981}. In particular, for a continuous random pair $(X,Y)$ with copula $C$, Spearman's rank correlation coefficient $\rho(C)$ is given by~\cite{schweizer1981,fredricks2007}
\[
\rho(C) = 12 \iint_{S} C(u,v)\,\dd u\,\dd v - 3 \in [-1, 1],
\]
with $\rho(W) = -1$, $\rho(\Pi) = 0$, and $\rho(M) = 1$.

A central theme in copula theory is the construction of tractable parametric and semiparametric families capable of capturing a wide spectrum of both positive and negative dependence~\cite{nelsen1999,saminger2021}. Classical one-parameter families often suffer from narrow attainable ranges of association: for instance, the standard Farlie--Gumbel--Morgenstern (FGM) family achieves only $\rho \in [-1/3, 1/3]$, prompting numerous polynomial, semiparametric, and perturbation-based extensions aimed at enlarging the correlation domain~\cite{bairamov2001,amblard2002,saminger2021}. In particular, Amblard and Girard~\cite{amblard2002} established sharp bounds on Spearman's $\rho$ and Kendall's $\tau$ for the additive separable family $C_\theta(u,v) = uv + \theta \varphi(u)\varphi(v)$. Similarly, the classical Ali--Mikhail--Haq (AMH) copula~\cite{ali1978},
\[
C_\theta^{\mathrm{AMH}}(u,v) = \frac{uv}{1 - \theta(1-u)(1-v)}, \qquad \theta \in [-1, 1],
\]
is restricted to relatively modest dependence, with Spearman's $\rho$ lying in the asymmetric interval $[33 - 48\ln 2, 4\pi^2 - 39] \approx [-0.2711, 0.4784]$~\cite{amh}. At the same time, constructing flexible models that accommodate strong negative dependence---approaching or attaining countermonotonicity---remains an active area of research with applications across risk management, reliability, and environmental modeling~\cite{elktaibi2022,ghosh2022}.

To overcome the limitations of the AMH family while preserving its analytical tractability, several authors have recently investigated \textit{ratio-type copulas} of the general form~\cite{chesneau2022,chesneau2023,elktaibi2024}
\[
B_\theta(u,v) = \frac{uv}{1 - \theta \phi(u,v)}\,, \hspace{3em}  0 \leq u,\, v \leq 1 \, ,\,  \theta \in \R,
\]
where $\phi$ is a real function defined on $S$. Because a general bivariate dependence function $\phi(u,v)$ makes admissibility and concordance analysis challenging, El Ktaibi, Bentoumi, and Mesfioui~\cite{elktaibi2024} focused on the subclass of \textit{separable (or separate) ratio-type copulas}, in which $\phi(u,v)$ factors as a product of two univariate generators $f,g \in C^1(I)$:
\begin{equation} \label{eq_D}
C_\theta(u,v) =  \frac{uv}{1 - \theta f(u) g(v)}\,, \hspace{3em} 0 \leq u,\, v \leq 1 \, ,\,  \theta \in \R.
\end{equation}
In~\cite{elktaibi2024}, sufficient conditions on $(f,g)$ and an admissible parameter interval for $\theta$ were derived, demonstrating via explicit examples that separable ratio-type copulas can be non-Archimedean, asymmetric, and substantially more flexible than the AMH copula. Subsequently, Adwan and Sottocornola~\cite{adwan2025} showed that those sufficient conditions are not necessary in general and obtained a sharper characterization of admissible parameters for concave decreasing generators.

Despite these structural advances, a fundamental question remained open: \emph{what are the exact upper and lower limits of Spearman's $\rho$ attainable within the entire class of separable ratio-type copulas~\eqref{eq_D}?} In particular, how far can positive dependence be pushed beyond the AMH upper limit $0.4784$, and can negative dependence approach the countermonotonic limit $\rho = -1$, or is there a structural obstruction separating separable ratio-type copulas from $W$?

The purpose of this paper is to resolve the upper-bound problem completely and to establish sharp structural, qualitative, and quantitative results for the lower-bound (infimum) problem. Throughout, we assume that $f, g \in C^1(I)$ are nonincreasing and vanish at $1$ (ensuring the marginal conditions in~\eqref{eq_D}). We begin with a simple scaling observation.

\begin{rem}\label{rem1}
	We can assume, without loss of generality, that $f(0) = g(0) = 1$ provided $f(0), g(0) > 0$.
\end{rem}
\begin{proof}
It is enough to observe that if $a, b \in \mathbb{R}^+$ and $(f, g)$ verify all the
	conditions for $C$ to be a copula with parameter $\theta$, then so does $(af, bg)$ with parameter $\theta/(ab)$. Furthermore, the
	value of $\rho$ is the same in the two cases.
\end{proof}

The remainder of the paper is organized as follows.
\begin{itemize}
    \item In Section~2, we introduce the positive-dependence class $\F_+$ ($\theta > 0$) and study the problem of maximizing Spearman's $\rho$. By bounding $f(u)$, $g(v)$, and $\theta$ in terms of the boundary quantity $N = \max\{\max_u(f-uf'), \max_v(g-vg')\}$, we dominate any admissible copula by a one-parameter family with piecewise-linear envelope $k_N(u) = \min\{1, N(1-u)\}$. Evaluating the resulting integral explicitly in terms of the dilogarithm function yields the upper bound $\rho^* \le 0.77839678\ldots$, attained at $N = 1.83874850\ldots$. We then prove via a concave $C^1$ smoothing that the copula generated by $k_N$ belongs to the uniform closure $\overline{\F_+}$, establishing that $\rho^* = 0.77839678\ldots$ is the exact supremum over $\F_+$ and the exact maximum if generators are enlarged to admit finitely many nondifferentiability points.
    \item In Section~3, we formulate the infimum problem for $\theta = -\lambda < 0$, rewriting~\eqref{eq_D} as $C(u,v) = uv/(1+a(u)b(v))$ for the class $\F_-$ with infimum $\rho_*$, establishing a generator-composition lemma (Lemma~\ref{change}) that regularizes singular factors, and introducing the subclasses $\F_k$ characterized by the corner density $C_{uv}(1,1) = 1-k$.
    \item In Section~4, we solve the infimum problem exactly within $\F_1$ ($C_{uv}(1,1)=0$). We prove that the sharp infimum is $\rho_0 = 3(1-\pi^2/8) = -0.70110165\dots$, show that $H_1(u,v) = (uv)^2/[uv+(1-u)(1-v)]$ is the unique uniform limit of any minimizing sequence (without attainment in $\F_1$), derive a quantitative corner-departure bound (Corollary~\ref{departure}), and present explicit smooth hyperbolic and piecewise sequences approaching $\rho_0$.
    \item In Section~5, we construct an explicit smooth perturbation of $H_1$ that reduces the slope at $u=1$, yielding a purely analytic proof---independent of any numerical quadrature or subdivision---that $\rho_* < \rho_0$.
    \item In Section~6, we uncover a geometric obstruction to approaching the Fr\'echet--Hoeffding lower bound $W$: under the transformation $R_C(u,v) = uv/C(u,v) - 1$, every $C \in \overline{\F_-}$ has vanishing $2\times 2$ minors on axis-parallel rectangles in the open upper triangle $T = \{u+v>1\}$, whereas $R_W$ has strictly positive Cauchy determinants. This forces the contact set $\{C = W\}\cap T$ to have planar Lebesgue measure zero and implies $\rho_* > -1$.
    \item In Section~7, we turn this four-point rank-one identity into a quantitative lower bound. Integrating over a one-parameter family of rectangles yields a moment inequality for $Z = U + V - 1$, from which a quadratic majorant produces the universal lower bound $\rho_* \ge -1 + 432688375/5025836184 = -0.91390718\ldots$ for the full (including asymmetric) class.
    \item In Section~8, inspired by Bernstein polynomial representations and approximations of copulas~\cite{sancetta2004}, we construct a smooth symmetric rational generator from a degree-$8$ Bernstein polynomial and certify its feasibility and upper bound $\rho(C) \le -0.75430690\ldots$ using exact integer and rational arithmetic via de Casteljau subdivision (implemented in Appendix~A).
    \item Finally, in Section~9, we prove that every copula in $\F_-$ admits a perturbation that strictly reduces $\rho$ (so $\rho_*$ is never attained in $\F_-$), establish that $\rho_*$ is equal to the infimum over copulas with strictly decreasing rational polynomial generators and strictly positive densities, and summarize the resulting bracket $-0.91390719 < \rho_* < -0.75430690$ together with the open extremal problem in $\overline{\F_-}$.
\end{itemize}


\section{The problem of the maximum}


We denote by $\F_+$ the class of bivariate separable ratio-type copulas of the form~\eqref{eq_D} with $\theta > 0$, where $f, g \in C^1([0,1])$ are nonincreasing generators normalized by $f(0) = g(0) = 1$ and $f(1) = g(1) = 0$. Let $\overline{\F_+}$ denote the uniform closure of $\F_+$ on $S = [0,1]^2$, and let $\rho^* = \sup_{C \in \F_+} \rho(C)$.

Let
\begin{equation*}
	G = \big(f - u f'\big)\big(g - v g'\big) - 2 u v f' g'.
\end{equation*}
 Define:
\begin{equation*}
	N_1 = \max_{0 \le u \le 1} (f - u f'), \qquad N_2 = \max_{0 \le v \le 1} (g - v g'),
\end{equation*}
and $N = \max(N_1, N_2)$.
\vspace{1em}

Let now assume that $(f,g,\theta)$ gives a copula.

\begin{pro}\label{pro3}
	$f \le 1$, $g \le 1$.
	\begin{proof}
		We assume $f$ and $g$  monotonic and, because of Remark \ref{rem1}, $f(0) = g(0) = 1$.
		Hence $\max(f) = f(0) = 1$ and $\max(g) = g(0) = 1$.
	\end{proof}
\end{pro}

\begin{pro}\label{pro_N}
	$N = \displaystyle \max_{\partial S} G$.
\end{pro}
\begin{proof}
		In order to study the maximum of $G$ on the boundary of $S$, we evaluate along
		$v = 0$ and $v = 1$:
		\begin{align*}
			v = 0 &\implies G(u,0) = f - u f' \implies G_{\max}(u,0) = N_1 \le N, \\
			v = 1 &\implies G(u,1) = (f - u f')(-g'(1)) - 2 u f'(u) g'(1) \\
			&\implies G(u,1) = -g'(1)(f + u f') \le -g'(1),
		\end{align*}
		and so $G_{\max}(u,1) = -g'(1)$.
		By definition:
		\begin{equation*}
			N_2 \ge g(1) - 1 \cdot g'(1) = -g'(1) \implies G_{\max}(u,1) \leq N_2 \le N.
		\end{equation*}
Analogously one can prove that $G \leq N$ if $u=0$ or $u=1$.
	\end{proof}

\begin{pro}\label{pro1}
	$f(u) \le N(1 - u)$ and $g(v) \le N(1 - v)$ for all $u, v \in [0, 1]$.
\end{pro}
\begin{proof}
	By definition of $N$ and Remark~\ref{rem1}, $N \ge N_1 \ge f(0) - 0 \cdot f'(0) = 1$. Thus the inequality holds at $u = 0$, since $f(0) = 1 \le N$.

	For $u \in (0, 1]$, the inequality $f(u) - u f'(u) \le N$ gives
	\[
		\frac{\mathrm{d}}{\mathrm{d}u}\!\left(\frac{f(u) - N}{u}\right) = \frac{u f'(u) - f(u) + N}{u^2} \ge 0.
	\]
	Hence $\dfrac{f(u) - N}{u}$ is nondecreasing on $(0, 1]$. Using $f(1) = 0$, we obtain
	\[
		\frac{f(u) - N}{u} \le \frac{f(1) - N}{1} = -N,
	\]
	and multiplying by $u > 0$ yields $f(u) \le N(1 - u)$. The proof for $g$ is identical.
\end{proof}

\begin{pro}
	$\theta \le \dfrac{1}{N}$.
\end{pro}
	\begin{proof}
		The mixed partial derivative of $C_\theta$ has numerator
		\[
			1 - \theta\Big[\big(f - u f'\big)\big(g - v g'\big) - 2 C_\theta(u,v) f' g'\Big] \ge 0
		\]
		everywhere on $S$ \cite{elktaibi2024}. Since $C_\theta(u,v) = uv$ on $\partial S$, the inequality
		\begin{equation*}
			1 - \theta\Big[\big(f - u f'\big)\big(g - v g'\big) - 2 u v f' g'\Big] \ge 0
		\end{equation*}
		holds everywhere on $\partial S$.
		In particular, setting $v = 0$ and using $g(0) = 1$ gives
		\begin{equation*}
			1 - \theta(f - u f') \ge 0 \implies \theta(f - u f') \le 1 \implies \theta N_1 \le 1 \implies \theta \le \frac{1}{N_1},
		\end{equation*}
		since $N_1 \ge f(0) - 0\cdot f'(0) = 1 > 0$. Setting $u = 0$ similarly yields $\theta \le \dfrac{1}{N_2}$, and hence $\theta \le \dfrac{1}{N}$.
	\end{proof}

\begin{theo}\label{thm:upper_bound}
$\rho^* \le 0.77839678\dots$
\end{theo}
\begin{proof}
Let $C_\theta \in \F_+$ be generated by $(f, g, \theta)$. By definition, $N \ge N_1 \ge f(0) - 0\cdot f'(0) = 1$.

If $N = 1$, then Propositions~\ref{pro1} and~\ref{pro3} together with $\theta \le 1/N = 1$ give $0 \le f(u) \le 1 - u$, $0 \le g(v) \le 1 - v$, and $0 < \theta \le 1$. Thus $C_\theta$ is bounded above pointwise on $S$ by the Ali--Mikhail--Haq copula $C_1^{\mathrm{AMH}}(u,v) = \dfrac{uv}{1 - (1-u)(1-v)}$, which gives
\[
	\rho(C_\theta) \le \rho\big(C_1^{\mathrm{AMH}}\big) = 4\pi^2 - 39 \approx 0.4784 < 0.77839678\dots.
\]

Assume now that $N > 1$, and consider the family of continuous functions (see Figure~\ref{fig:k_N_function})
\begin{equation*}
	k_N(u) = \begin{cases}
		1 & \text{if } 0 \le u \le 1 - \dfrac{1}{N}, \\[8pt]
		N(1 - u) & \text{if } 1 - \dfrac{1}{N} < u \le 1.
	\end{cases}
\end{equation*}

\begin{figure}[htbp]
    \centering
    \begin{tikzpicture}[
        scale=5,
        >=Stealth,
        axis_line/.style={thin, ->},
        red_line/.style={line width=4pt, color=red!80!black, line cap=round, line join=round},
        dashed_line/.style={dashed, thick},
        dot/.style={circle, fill=black, inner sep=1.5pt, draw=black}
    ]
        \draw[axis_line] (0,0) -- (1.3,0) node[right] {\(u\)};
        \draw[axis_line] (0,0) -- (0,1.6) node[above] {\(k_N(u)\)};
        \node[below left] at (0,0) {\(0\)};

        \coordinate (x_tick) at (0.286,0); 
        \draw[dashed_line] (x_tick) -- (0.286,1);
        \node[below] at (x_tick) {\(1 - \dfrac{1}{N}\)};
        
        \coordinate (x_one) at (1,0);
        \node[below] at (x_one) {\(1\)};
        
        \node[left] at (0,1) {\(1\)};
        \node[left] at (0,1.4) {\(N\)};

        \draw[thin, gray!80] (0,1.4) -- (0.286,1);

        \draw[red_line] (0,1) -- (0.286,1);
        \draw[red_line] (0.286,1) -- (1,0);

        \node[dot] at (0,1.4) {};
        \node[dot] at (1,0) {};
    \end{tikzpicture}
    \caption{The graph of the function \(k_N(u)\) for \(N > 1\).}
    \label{fig:k_N_function}
\end{figure}
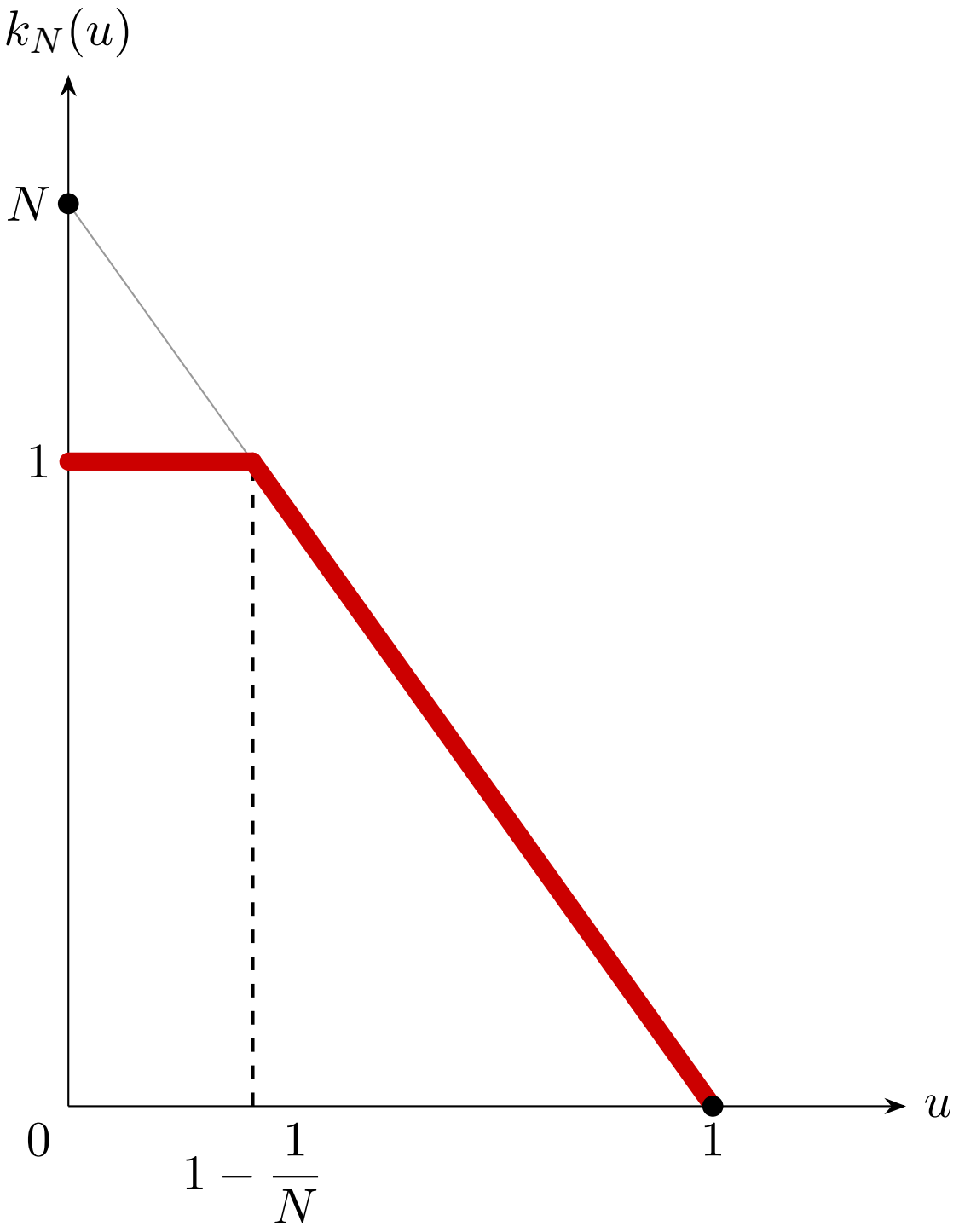

From Propositions~\ref{pro1} and~\ref{pro3}, we have $0 \le f(u) \le k_N(u)$ and $0 \le g(v) \le k_N(v)$ for all $u, v \in [0, 1]$. Combined with $0 < \theta \le \frac{1}{N}$, this implies
\[
	0 \le \theta f(u) g(v) \le \frac{1}{N} k_N(u) k_N(v) \le \frac{1}{N} < 1 \qquad \text{for all } (u, v) \in S.
\]
Consequently,
\begin{align*}
	\rho(C_\theta) &= 12 \iint_S \frac{u v}{1 - \theta f(u) g(v)} \dd u \dd v - 3 \\
	&\le 12 \iint_S \frac{u v}{1 - \dfrac{1}{N} f(u) g(v)} \dd u \dd v - 3 \\
	&\le 12 \iint_S \frac{u v}{1 - \dfrac{1}{N} k_N(u) k_N(v)} \dd u \dd v - 3 = \rho(N).
\end{align*}

Splitting $S$ at $u_0 = 1 - \frac{1}{N}$ into the four subrectangles $[0, u_0]^2$, $[0, u_0] \times [u_0, 1]$, $[u_0, 1] \times [0, u_0]$, and $[u_0, 1]^2$, on each of which $k_N(u)$ and $k_N(v)$ are affine, we evaluate $\rho(N)$ explicitly as
\begin{multline}\label{dilog}
\rho(N) = \frac{3}{N^{3}} \Big[ \left(4 N^{2}+4 N\right) \mathit{dilog}\!\left(\dfrac{N-1}{N}\right)
 - \left(8 N^{2}-8 N\right) \ln\!\left(\dfrac{N-1}{N}\right) \\[1ex]
+ N^{2}-13 N -1 \Big],
\end{multline}
where $\displaystyle \mathit{dilog}(x) = \int_1^x \frac{\ln t}{1 - t} \dd t$.

On $(1, \infty)$, the smooth function~\eqref{dilog} satisfies $\lim_{N \to 1^+} \rho(N) = 4\pi^2 - 39$ and $\lim_{N \to \infty} \rho(N) = 0$. 

To justify the unique maximum, put $x=1/N$ and $R(x)=\rho(1/x)$ for $0<x<1$.
Expanding the logarithm and dilogarithm in~\eqref{dilog} gives
\[
 R(x)=3x-3x^2+12\sum_{n=4}^{\infty}
 \frac{x^n}{(n-1)^2(n-2)^2},\qquad
 R'''(x)=12\sum_{n=4}^{\infty}
 \frac{n x^{n-3}}{(n-1)(n-2)}>0.
\]
Thus $R'$ is strictly convex. Moreover,
\[
 R'(0^+)=3,\qquad R'(1^-)=6\pi^2-60<0.
\]
Continuity gives a zero $x^*\in(0,1)$ of $R'$. There cannot be two such zeros:
strict convexity would place the second strictly below the chord joining
the first to the negative endpoint value at $1$. Hence $R'$ is positive
before $x^*$ and negative after it, so $R$ has a unique global maximum.
Consequently, $\rho(N)$ has its unique global maximum at $N^*=1/x^*$.
Numerical evaluation gives $N^*=1.83874850\dots$ and
$\rho(N^*)=0.77839678\dots$ (see Figure~\ref{fig1}).
Taking the supremum over all $C_\theta\in\F_+$ yields
$\rho^*\le\rho(N^*)$.
\end{proof}

\begin{figure}[htbp]
\begin{center}
\includegraphics[scale=0.5]{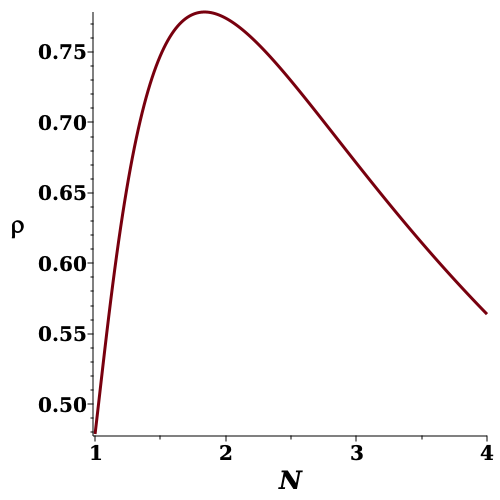}
\caption{The function $\rho(N)O$ when $f=k_N$ and $g=k_N$.}
\label{fig1}
\end{center}
\end{figure}

Although $k_N$ is only piecewise linear and not $C^1$ at the corner $u_0 = 1 - \frac{1}{N}$, we now show that the associated envelope function is a genuine copula and lies in the uniform closure $\overline{\F_+}$.

\begin{theo}\label{thm:kN_closure}
For every $N > 1$, the function
\[
C_N(u,v) = \frac{uv}{1 - \dfrac{1}{N} k_N(u) k_N(v)}, \qquad (u,v) \in S,
\]
is a bivariate copula and belongs to $\overline{\F_+}$.
\end{theo}
\begin{proof}
Fix $N > 1$ and let $u_0 = 1 - \frac{1}{N} \in (0,1)$. For $0 < \epsilon < \min(u_0, 1 - u_0)$, define the concave $C^1$ quadratic-spline smoothing of $k_N$:
\[
f_\epsilon(u) = \begin{cases}
1, & 0 \le u \le u_0 - \epsilon, \\[4pt]
1 - \dfrac{N}{4\epsilon}(u - u_0 + \epsilon)^2, & u_0 - \epsilon \le u \le u_0 + \epsilon, \\[6pt]
N(1 - u), & u_0 + \epsilon \le u \le 1.
\end{cases}
\]
Direct inspection shows that $f_\epsilon \in C^1([0,1])$ is nonincreasing, satisfies $f_\epsilon(0) = 1$, $f_\epsilon(1) = 0$, and $0 \le k_N(u) - f_\epsilon(u) \le \frac{N\epsilon}{4}$ for all $u \in [0,1]$. Thus $f_\epsilon \to k_N$ uniformly on $[0,1]$ as $\epsilon \to 0^+$.

Consider the symmetric candidate copula with fixed parameter $\theta = \frac{1}{N}$:
\[
C_\epsilon(u,v) = \frac{uv}{1 - \dfrac{1}{N} f_\epsilon(u) f_\epsilon(v)}.
\]
The margins and grounding conditions hold immediately, and the denominator satisfies $1 - \frac{1}{N} f_\epsilon(u) f_\epsilon(v) \ge 1 - \frac{1}{N} > 0$ on $S$. Moreover, the first partial derivatives of $C_\epsilon$ are Lipschitz continuous on $S$. Setting $A_\epsilon(u) = f_\epsilon(u) - u f_\epsilon'(u)$, the mixed partial derivative $\frac{\partial^2 C_\epsilon}{\partial u \partial v}$ on the open smooth pieces has the same sign as
\[
N_\epsilon(u,v) = \left(1 - \frac{f_\epsilon(u) f_\epsilon(v)}{N}\right)\left(1 - \frac{A_\epsilon(u) A_\epsilon(v)}{N}\right) + \frac{2}{N} u v f_\epsilon'(u) f_\epsilon'(v).
\]
Partition $[0,1]$ into $I_1 = [0, u_0 - \epsilon]$, $I_2 = [u_0 - \epsilon, u_0 + \epsilon]$, and $I_3 = [u_0 + \epsilon, 1]$. Because $f_\epsilon$ is concave, $A_\epsilon$ is nondecreasing on $[0,1]$, increasing from $1$ on $I_1$ to $N$ on $I_3$, so $1 \le A_\epsilon(u) \le N$ everywhere. We verify $N_\epsilon(u,v) \ge 0$ on each product region (using symmetry in $u$ and $v$):
\begin{itemize}
    \item \emph{Region $I_1 \times [0,1]$ (and $[0,1] \times I_1$):} Here $f_\epsilon(u) = A_\epsilon(u) = 1$ and $f_\epsilon'(u) = 0$, so
    \[
    N_\epsilon(u,v) = \left(1 - \frac{f_\epsilon(v)}{N}\right)\left(1 - \frac{A_\epsilon(v)}{N}\right) \ge 0.
    \]
    \item \emph{Region $I_3 \times I_3$:} Writing $1 - u = x/N$ and $1 - v = y/N$ with $x, y \in [0, 1 - N\epsilon]$, we have $f_\epsilon(u) = x$, $f_\epsilon(v) = y$, $f_\epsilon'(u) = f_\epsilon'(v) = -N$, and $A_\epsilon(u) = A_\epsilon(v) = N$. Substituting these into $N_\epsilon$ yields
    \[
    N_\epsilon(u,v) = 1 + N - 2x - 2y + xy\left(1 + \frac{1}{N}\right).
    \]
    This expression is affine in each of $x$ and $y$ separately and takes the values $N+1$, $N-1$, $N-1$, and $\frac{(N-1)^2}{N}$ at the four corners of $[0,1]^2$, all strictly positive for $N > 1$.
    \item \emph{Region $I_2 \times I_3$ (and $I_3 \times I_2$):} Set $f = f_\epsilon(u) \in [1 - N\epsilon, 1]$ and $p = -u f_\epsilon'(u) \ge 0$. Since $f_\epsilon(v) = N(1-v)$, $f_\epsilon'(v) = -N$, and $A_\epsilon(v) = N$, we obtain
    \[
    N_\epsilon(u,v) = \bigl(1 - f(1-v)\bigr)(1 - f) + p\bigl[2v - 1 + f(1-v)\bigr].
    \]
    Since $f \ge 1 - N\epsilon$ and $v \ge u_0 + \epsilon = 1 - \frac{1}{N} + \epsilon$, we have
    \[
    2v - 1 + f(1-v) \ge v - N\epsilon(1-v) \ge u_0 + N\epsilon^2 > 0,
    \]
    and hence $N_\epsilon(u,v) \ge 0$.
    \item \emph{Region $I_2 \times I_2$:} Parametrize $u = u_0 - \epsilon + 2\epsilon s$ and $v = u_0 - \epsilon + 2\epsilon t$ with $s, t \in [0,1]$. Then:
    \begin{align*}
    f_\epsilon(u) &= 1 - N\epsilon s^2 \ge 1 - N\epsilon \implies N - f_\epsilon(u) f_\epsilon(v) \le N - 1 + 2N\epsilon, \\
    p &= -u f_\epsilon'(u) = N s(u_0 - \epsilon + 2\epsilon s) \ge (N - 1 - N\epsilon)s, \\
    q &= -v f_\epsilon'(v) = N t(u_0 - \epsilon + 2\epsilon t) \ge (N - 1 - N\epsilon)t, \\
    A_\epsilon(u) &= 1 + (N-1)s - N\epsilon s(1-s) \le 1 + (N-1)s,
    \end{align*}
    so $A_\epsilon(u)A_\epsilon(v) - N \le (N-1)\bigl[s + t + (N-1)st - 1\bigr]$. Whenever $A_\epsilon(u)A_\epsilon(v) \le N$, both terms of $N_\epsilon$ are nonnegative. Whenever $A_\epsilon(u)A_\epsilon(v) > N$,
    \[
    N^2 N_\epsilon(u,v) \ge -(N - 1 + 2N\epsilon)(N-1)\bigl[s + t + (N-1)st - 1\bigr] + 2N(N - 1 - N\epsilon)^2 st.
    \]
    Because $N > 1$ implies $2N(N-1)^2 > (N+1)(N-1)^2$, for all sufficiently small $\epsilon > 0$ we have $2N(N - 1 - N\epsilon)^2 \ge (N+1)(N-1)(N - 1 + 2N\epsilon)$, which gives
    \[
    N^2 N_\epsilon(u,v) \ge (N-1)(N - 1 + 2N\epsilon)\bigl[(1-s)(1-t) + st\bigr] \ge 0.
    \]
\end{itemize}
Therefore $N_\epsilon \ge 0$ everywhere on the open smooth pieces for all sufficiently small $\epsilon > 0$. Since the first partial derivatives of $C_\epsilon$ are continuous across the lines $u = u_0 \pm \epsilon$ and $v = u_0 \pm \epsilon$, integrating $\frac{\partial^2 C_\epsilon}{\partial u \partial v} \ge 0$ over any rectangle shows that $C_\epsilon \in \F_+$. Finally, because $f_\epsilon \to k_N$ uniformly and $1 - \frac{1}{N} f_\epsilon(u) f_\epsilon(v) \ge 1 - \frac{1}{N} > 0$, it follows that $C_\epsilon \to C_N$ uniformly on $S$. Thus $C_N$ is a copula and $C_N \in \overline{\F_+}$.
\end{proof}

\begin{coro}\label{cor:rho_star}
The supremum of Spearman's $\rho$ over $\F_+$ is
\[
\rho^* = \sup_{C \in \F_+} \rho(C) = \rho(N^*) = 0.77839678\dots,
\]
where $N^* = 1.83874850\dots$. Moreover, if we enlarge the admissible class of positive-dependence separable ratio-type copulas to continuous nonincreasing generators $f, g$ that admit finitely many nondifferentiability points in $[0,1]$, then $\rho^*$ is attained as the maximum of Spearman's $\rho$ (realized by $C_{N^*}$).
\end{coro}
\begin{proof}
By Theorem~\ref{thm:kN_closure}, $C_{N^*} \in \overline{\F_+}$, so there exists a sequence $(C_n)_{n \ge 1} \subset \F_+$ converging uniformly to $C_{N^*}$ on $S$. Since $\rho(C) = 12 \iint_S C(u,v) \dd u \dd v - 3$ is continuous with respect to uniform convergence, $\rho(C_n) \to \rho(C_{N^*}) = \rho(N^*) = 0.77839678\dots$, whence $\rho^* \ge \rho(N^*)$. Combined with Theorem~\ref{thm:upper_bound}, this yields $\rho^* = \rho(N^*)$.

Now let $C_\theta$ be a copula in the enlarged class with $\theta > 0$ and continuous nonincreasing generators $f, g : [0,1] \to \R$ satisfying $f(1) = g(1) = 0$. Since $f$ and $g$ are nonincreasing and vanish at $1$, we have $f, g \ge 0$ on $[0,1]$. If $f(0) = 0$ or $g(0) = 0$, then $f \equiv 0$ or $g \equiv 0$, so $C_\theta = \Pi$ and $\rho(C_\theta) = 0 < \rho(N^*)$. Otherwise $f(0), g(0) > 0$, and by Remark~\ref{rem1} we may rescale to normalize $f(0) = g(0) = 1$ while keeping $\theta > 0$; monotonicity then gives $0 \le f(u) \le 1$ and $0 \le g(v) \le 1$ for all $u, v \in [0,1]$.

Let $D_f, D_g \subset (0,1)$ denote the sets of points in $(0,1)$ at which $f$ and $g$ are differentiable, respectively (each having finite complement in $(0,1)$), and define
\[
N_1 = \sup_{u \in D_f} \big(f(u) - u f'(u)\big), \qquad N_2 = \sup_{v \in D_g} \big(g(v) - v g'(v)\big), \qquad N = \max(N_1, N_2).
\]
For every $(u,v) \in (0,1]^2$, since $C_\theta(u,v) = \frac{uv}{1 - \theta f(u)g(v)}$ is finite and nonnegative while $uv > 0$, we must have $1 - \theta f(u)g(v) > 0$. By the Fr\'echet--Hoeffding upper bound $C_\theta(u,v) \le v$, it follows that
\[
\frac{uv}{1 - \theta f(u)g(v)} \le v \implies 1 - \theta f(u)g(v) \ge u \qquad \text{for all } (u,v) \in (0,1]^2.
\]
Letting $v \to 0^+$ and using the continuity of $g$ at $0$ with $g(0) = 1$ yields
\[
1 - \theta f(u) \ge u > 0 \qquad \text{for all } u \in (0,1].
\]
Hence the right-hand partial derivative at $v = 0$,
\[
C_v(u, 0) = \lim_{v \to 0^+} \frac{C_\theta(u, v) - C_\theta(u, 0)}{v} = \lim_{v \to 0^+} \frac{u}{1 - \theta f(u)g(v)} = \frac{u}{1 - \theta f(u)},
\]
is well-defined on $(0,1]$. Moreover, for any $0 < u_1 \le u_2 \le 1$ and $v \in (0,1]$, applying~\eqref{eq_C} to $[u_1, u_2] \times [0, v]$ and using $C_\theta(\cdot, 0) = 0$ gives $C_\theta(u_2, v) - C_\theta(u_1, v) \ge 0$; dividing by $v$ and letting $v \to 0^+$ shows that $C_v(\cdot, 0)$ is nondecreasing on $(0,1]$. Differentiating at any $u \in D_f$ yields
\[
\frac{\mathrm{d}}{\mathrm{d}u} C_v(u, 0) = \frac{1 - \theta\big(f(u) - u f'(u)\big)}{\big(1 - \theta f(u)\big)^2} \ge 0,
\]
so $f(u) - u f'(u) \le \frac{1}{\theta}$ for all $u \in D_f$, whence $N_1 \le \frac{1}{\theta}$. By a symmetric argument using $C_\theta(u,v) \le u$ and $C_u(0, v) = \frac{v}{1 - \theta g(v)}$, we obtain $N_2 \le \frac{1}{\theta}$, and hence $N \le \frac{1}{\theta} < \infty$. Furthermore, since $f$ is nonincreasing, $f'(u) \le 0$ and thus $f(u) - u f'(u) \ge f(u)$ for every $u \in D_f$. Because $(0,1) \setminus D_f$ is finite, letting $D_f \ni u \to 0^+$ and using the continuity of $f$ at $0$ yields $N_1 \ge f(0) = 1$. Therefore $N \ge 1$ and $\theta \le \frac{1}{N}$.

Next, consider the continuous function $\psi(u) = \frac{f(u) - N}{u}$ on $(0,1]$. At every $u \in D_f$,
\[
\psi'(u) = \frac{u f'(u) - f(u) + N}{u^2} \ge 0.
\]
Partitioning $(0,1]$ at the finitely many points of $(0,1) \setminus D_f$ into finitely many subintervals, $\psi$ is nondecreasing on each subinterval (by the Mean Value Theorem on its interior and continuity on $(0,1]$), and hence globally nondecreasing on $(0,1]$. Consequently, $\psi(u) \le \psi(1) = -N$ for all $u \in (0,1]$, giving $f(u) \le N(1 - u)$ on $(0,1]$ (and at $u = 0$ since $f(0) = 1 \le N$). By symmetry, $g(v) \le N(1 - v)$ on $[0,1]$.

Applying the same estimate as in Theorem~\ref{thm:upper_bound} (separating $N = 1$ and $N > 1$) yields $\rho(C_\theta) \le \rho(N^*)$ for every copula in the enlarged class. Finally, $k_{N^*}$ is continuous, nonincreasing, normalized by $k_{N^*}(0) = 1$ and $k_{N^*}(1) = 0$, and differentiable everywhere on $[0,1]$ except at $u_0 = 1 - \frac{1}{N^*}$. By Theorem~\ref{thm:kN_closure}, $C_{N^*}$ is a valid copula, so it belongs to the enlarged class and attains the maximum $\rho(C_{N^*}) = \rho^*$.
\end{proof}


\section{The problem of the infimum}


We assume $f,g\in C^1[0,1]$ are nonincreasing, take the value $1$ at $0$ and vanish at $1$. We require $C$ to be a genuine bivariate copula. The original parameter is $\theta=-\lambda$. Positive $\theta$ with positive denominator gives $C\ge uv$ and $\rho(C)\ge0$, so only $\lambda>0$ matters for the infimum. Absorb the parameter into two factors and write
\begin{equation}\label{fam}
 C(u,v)=\frac{uv}{1+a(u)b(v)},\qquad \rho(C)=12 \iint_{S}C(u,v)\dd u\dd v-3 .
\end{equation}
Any finite nonnegative nonincreasing factors vanishing at $1$, with $a(0)b(0)>0$, give the original normalization by $\lambda=a(0)b(0)$, $f=a/a(0)$ and $g=b/b(0)$. Denote the resulting class of copulas by $\F_-$ and its infimum by $\rho_*$. All upper constructions also satisfy strict decrease. The choice $f(u)=g(u)=1-u$ is the classical Ali--Mikhail--Haq form on its usual admissible parameter interval \cite{amh}.

Set $A_a=a-ua'$, $A_b=b-vb'$. Differentiation, as in \cite[Section 2]{elktaibi2024}, gives
\begin{equation}\label{density}
 C_{uv}=\frac{P}{(1+ab)^3},\qquad
 P=(1+ab)(1+A_a A_b)-2uv a'b'.
\end{equation}
The margins and grounding follow from \eqref{fam}. Integrating \eqref{density} over rectangles shows that $P\ge0$ implies the copula property. Conversely, rectangle increments and continuity of $C_{uv}$ give $P\ge0$ on the closed square for a copula.

We will also use factors defined only on $(0,1]$ which may diverge at $0$. In that case $0\le C\le uv$ gives the continuous grounded extension on the axes. Nonnegative density in the open square and the usual margins suffice by taking limits of interior rectangles.

\begin{lemma}[A change of generator argument]\label{change}
Suppose $a,b$ are positive inside $(0,1)$ and \eqref{fam} defines a copula. Replacing $a(u)$ by $a(\phi(u))$ preserves the copula property if $\phi(1)=1$, $0<\phi(u)<1$ for $0<u<1$, and $0\le u\phi'(u)\le\phi(u)$. The corresponding change in the second variable is also allowed.
\end{lemma}
\begin{proof}
At an interior pair put $z=ab$, $p=-ua'/a$ and $q=-vb'/b$. In these variables \eqref{density} has numerator
\[
 (1+z+zp)(1+z+zq)-zpq .
\]
For fixed $z,q$ it is affine in $p$ and positive at $p=0$. Thus decreasing a feasible nonnegative $p$ preserves feasibility. Relative to the old point $(\phi(u),v)$, the new point has the same $z,q$ and its $p$ is multiplied by $u\phi'(u)/\phi(u)\in[0,1]$. Apply the same argument to the second coordinate. The margins and the extension to the axes follow as above.
\end{proof}
In particular, $\phi_\epsilon(u)=\epsilon+(1-\epsilon)u$ turns a factor singular at zero into a finite one. The resulting copulas converge pointwise in the interior, and their Spearman coefficients converge by dominated convergence.
\vspace{1em}

Let $m=-a'(1)$, $n=-b'(1)$, $k=mn$. The corner density is
\[
 C_{uv}(1,1)=1-k,\qquad 0\le k\le1 .
\]

Let us call $\F_k$ the copulas in $\F_-$ with corner density $1-k$.


\section{The family \texorpdfstring{\(\F_1\)}{F1}}


For this family of copulas, the infimum can be calculated exactly.

\begin{theo}[Sharp corner condition]\label{corner}
For $C\in\F_k$ with $0<k\le1$ there is a pointwise bound on the open square,
\begin{equation}\label{envelope}
 C(u,v)\ge H_k(u,v):=\frac{(uv)^2}{uv+k^{-1}(1-u)(1-v)} .
\end{equation}
For $k=0$ we use only the trivial bound $C\ge0$.
Within the subclass $\F_1$ the exact infimum is
\begin{equation}\label{rho_0}
 \rho_0=3(1-\pi^2/8).
\end{equation}
The unique uniform limit of any minimizing sequence in this subclass is $H_1$. Smooth strictly decreasing symmetric factors approach it. No finite pair of factors attains this value within the subclass.
\end{theo}
\begin{proof}
On $v=1$ formula \eqref{density} reduces to $1+n(ua(u))'\ge0$. Integrating from $u$ to $1$ gives $u a(u)\le(1-u)/n$. Likewise $v b(v)\le(1-v)/m$. Multiplication gives \eqref{envelope}.

Write $H=H_1$. Its factor is $a_0(u)=(1-u)/u$ in both coordinates. To verify feasibility, multiply $P$ in \eqref{density} by $(uv)^2$. For $a_0$ the resulting polynomial is
\begin{equation}\label{P0}
 2(1-u)(1-v)(2-u-v+2uv)\ge0.
\end{equation}
For $0<e<1$ put
\[
 \phi(u)=\frac{u+e(1-u)}{1+e(1-u)},\qquad
 a_e(u)=a_0(\phi(u))=\frac{1-u}{u+e(1-u)} .
\]
Here $\phi(u)\ge u$, $\phi'(u)=[1+e(1-u)]^{-2}\le1$ and $-a_e'(1)=1$. Lemma~\ref{change} gives finite smooth copulas with $k=1$. As $e\downarrow0$ their rho tends to $\rho(H)$.

To evaluate this limit, take independent $X,Y$ uniform on $[-1,1]$ and set $u=(1+X)/2$, $v=(1+Y)/2$. Then
\[
 \iint H=\tfrac18\E\frac{(1+X)^2(1+Y)^2}{1+XY}.
\]
Expanding the denominator and pairing the even and odd powers yields, with $j=1,3,5,\ldots$,
\[
 8\iint H=\sum_{j\ {\rm odd}\ge1}
 \left[\left(\frac1j+\frac1{j+2}\right)^2-\frac4{(j+2)^2}\right]
 =4-\frac{\pi^2}{4}.
\]
Indeed $2/[j(j+2)]=1/j-1/(j+2)$ and $\sum_{j\ {\rm odd}}j^{-2}=\pi^2/8$. The series of integrated absolute terms is finite (its terms are $O(j^{-2})$, also with $|X|,|Y|$), which justifies the expansion. This gives $\rho(H)=\rho_0$.

Every copula is coordinatewise $1$-Lipschitz, by its margins and rectangle inequalities. The copulas are therefore compact in the uniform topology of $C^0(S)$ (their defining conditions are closed). Every uniform subsequential limit of a minimizing sequence in $\F_1$ dominates $H$ and has the same integral. Continuity forces it to equal $H$ everywhere. Finally, $uv/H-1=(1-u)(1-v)/(uv)$ is unbounded as $u\downarrow0$ with $v$ fixed in $(0,1)$, whereas a finite pair has bounded product.
\end{proof}

There is also a quantitative form of convergence at $k=1$.

\begin{pro}[Quantitative convergence at $k=1$]
Let $C \in \mathcal{F}_1$ and let $H$ be the limiting copula with $\rho(H) = \rho_0 = 3\bigl(1 - \pi^2/8\bigr)$. Then
\begin{equation}\label{eq:main}
\|C - H\|_{\infty}^{3} \;\le\; \frac{8}{3}\bigl(\rho(C) - \rho_0\bigr).
\end{equation}
\end{pro}

\begin{proof}
Set $D = C - H$ and $d = \|D\|_{\infty}$. If $d = 0$ the claim is trivial, so assume $d > 0$.

\medskip
\noindent
\textbf{Step 1: Positivity and regularity of $D$.}
By the sharp corner condition (Theorem~4.1), every $C \in \mathcal{F}_1$ satisfies the pointwise bound $C \ge H_1 = H$ on the open square, so
\[
D(u,v) \ge 0 \qquad \text{for all } (u,v) \in [0,1]^2.
\]
Every copula is coordinatewise $1$-Lipschitz: for $u_1 \le u_2$ and fixed $v$, the rectangle inequality applied to $[u_1,u_2]\times[0,v]$ gives
$0 \le C(u_2,v) - C(u_1,v) \le u_2 - u_1$, and the same holds for $H$. Hence
\[
|D(u_2,v) - D(u_1,v)| \le u_2 - u_1,
\qquad
|D(u,v_2) - D(u,v_1)| \le v_2 - v_1,
\]
i.e.\ $D$ is $1$-Lipschitz in each coordinate.

\medskip
\noindent
\textbf{Step 2: The maximum is attained at distance at least $d$ from the boundary.}
Since $D$ is continuous on the compact square, $d$ is attained at some point $(u^*, v^*)$, i.e.\ $D(u^*, v^*) = d$.
On the entire boundary we have $D = 0$: indeed, the marginal conditions give $C(u,0) = H(u,0) = 0$, $C(u,1) = H(u,1) = u$ and symmetrically in $v$. In particular $D(0, v^*) = 0$, so the Lipschitz property yields
\[
d = D(u^*, v^*) - D(0, v^*) \;\le\; u^*.
\]
Applying the same argument to the values $D(1, v^*) = 0$, $D(u^*, 0) = 0$ and $D(u^*, 1) = 0$ gives
\[
d \;\le\; \min\bigl\{u^*,\, 1 - u^*,\, v^*,\, 1 - v^*\bigr\}.
\]
Thus the inward intervals $[u^* - \tfrac{d}{4}, u^*]$ and $[v^* - \tfrac{d}{4}, v^*]$ are well defined.

\medskip
\noindent
\textbf{Step 3: A lower bound for $D$ near the maximum.}
Consider the rectangle
\[
R = [u^* - \tfrac{d}{4},\, u^*] \times [v^* - \tfrac{d}{4},\, v^*].
\]
For every $(u,v) \in R$, the Lipschitz estimates in each coordinate give
\[
D(u,v) \;\ge\; D(u^*, v^*) - (u^* - u) - (v^* - v) \;\ge\; d - \frac{d}{4} - \frac{d}{4} = \frac{d}{2}.
\]

\medskip
\noindent\emph{Step 4: Integration.}
Using $D \ge 0$ on $[0,1]^2$, $D \ge d/2$ on $R$, and $\operatorname{area}(R) = (d/4)^2$,
\[
\rho(C) - \rho_0
= 12 \iint_{[0,1]^2} D(u,v)\,\mathrm{d}u\,\mathrm{d}v
\;\ge\; 12 \iint_R D(u,v)\,\mathrm{d}u\,\mathrm{d}v
\;\ge\; 12 \cdot \frac{d}{2} \cdot \left(\frac{d}{4}\right)^{2}
= \frac{3}{8}\, d^{3}.
\]
Multiplying both sides by $8/3$ yields \eqref{eq:main}.
\end{proof}

\begin{figure}[htbp]
\centering
\begin{tikzpicture}[x=7.5cm,y=3.5cm,font=\small]
\draw[->] (0,0)--(1.08,0) node[right] {$u$};
\draw[->] (0,0)--(0,1.12) node[above] {$u\,a(u)$};
\node[below left] at (0,0) {$0$}; \node[below] at (1,0) {$1$};
\node[left] at (0,1) {$1$};
\draw[black!75,thick] (0,1)--(1,0);
\draw[geomteal,very thick,domain=0:1,samples=120] plot (\x,{\x*(1-\x)/(.05+.95*\x)});
\draw[geomrust,thick,dashed,domain=0:1,samples=100] plot (\x,{\x*(1-\x)/(.5+.5*\x)});
\draw[black!75,thick] (1.12,.85)--(1.21,.85) node[right,black] {$1-u$};
\draw[geomteal,very thick] (1.12,.65)--(1.21,.65) node[right,black] {$e=1/20$};
\draw[geomrust,thick,dashed] (1.12,.45)--(1.21,.45) node[right,black] {$e=1/2$};
\end{tikzpicture}
\caption{The edge estimate when $m=n=1$ gives $u\,a(u)\le1-u$. The smooth factors $a_e$ in Theorem~\ref{corner} have $u\,a_e(u)\uparrow1-u$ at every $u>0$ as $e\downarrow0$. At $u=0$ each finite factor gives zero, explaining the singular factor in the limiting copula.}
\label{fig:corner}
\end{figure}
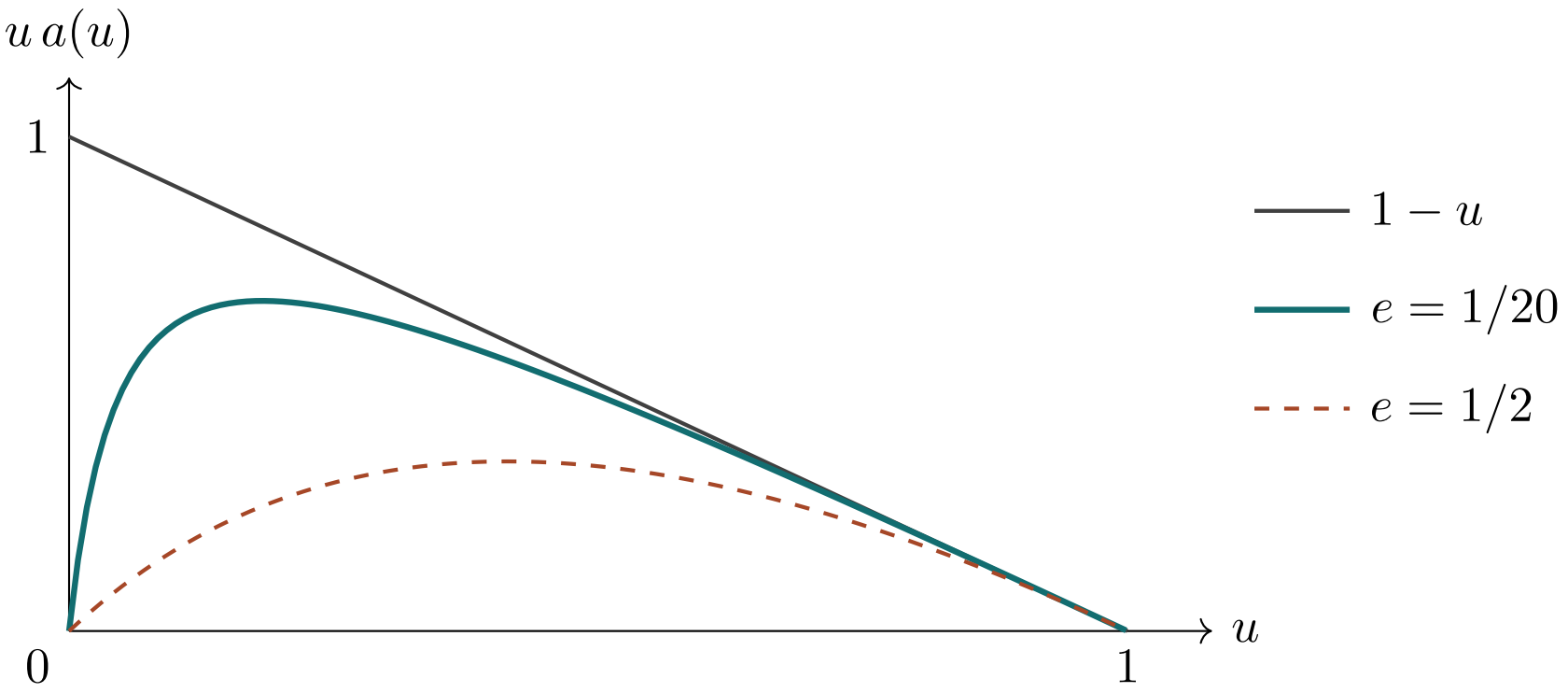

\begin{coro}[Departure from the corner condition]\label{departure}
If $\rho(C)\le\rho_0-\Delta$ for $\Delta>0$, then
\[
 k\le \left(\frac{3-\Delta}{3+\Delta}\right)^2.
\]
\end{coro}
\begin{proof}
For \(0 < k \le 1\), define the ratio 
\[
t = \frac{(1-u)(1-v)}{uv}.
\]
Note that \(t \ge 0\) for all \(u,v \in (0,1)\). By Theorem \ref{corner}, the sharp corner condition gives the pointwise lower bound \(C(u,v) \ge H_k(u,v)\), where
\[
H_k(u,v) = \frac{(uv)^2}{uv + k^{-1}(1-u)(1-v)}.
\]
We can rewrite the two bounding functions \(H_k\) and \(H_1\) in terms of \(t\):
\[
H_1(u,v) = \frac{uv}{1 + t} \quad \text{and} \quad H_k(u,v) = \frac{uv}{1 + t/k}.
\]
We want to bound the maximum difference between \(H_1\) and \(H_k\). Consider the function
\[
f(t) = \frac{1}{1+t} - \frac{1}{1+t/k}.
\]
Differentiating \(f(t)\) with respect to \(t\) and setting the derivative to zero yields the maximum at \(t = \sqrt{k}\). Substituting this back into \(f(t)\) gives:
\[
f(\sqrt{k}) = \frac{1}{1+\sqrt{k}} - \frac{1}{1+1/\sqrt{k}} = \frac{1-\sqrt{k}}{1+\sqrt{k}}.
\]
Thus, for all \(t \ge 0\),
\[
H_1(u,v) - H_k(u,v) = uv \left( \frac{1}{1+t} - \frac{1}{1+t/k} \right) \le uv \frac{1-\sqrt{k}}{1+\sqrt{k}}.
\]
Since \(C \ge H_k\), we have \(C - H_1 \ge H_k - H_1\). Integrating over the unit square and multiplying by 12 yields the difference in Spearman's rho:
\[
\rho(C) - \rho_0 = 12 \iint_{S} (C - H_1) \, du \, dv \ge 12 \iint_{S} (H_k - H_1) \, du \, dv.
\]
Using \(\iint uv \, du \, dv = \frac{1}{4}\), we obtain
\[
\rho(C) - \rho_0 \ge 12 \left( -\frac{1}{4} \right) \frac{1-\sqrt{k}}{1+\sqrt{k}} = -3 \frac{1-\sqrt{k}}{1+\sqrt{k}}.
\]
Rearranging the inequality gives
\[
\rho_0 - \rho(C) \le 3 \frac{1-\sqrt{k}}{1+\sqrt{k}}.
\]
By assumption, \(\rho(C) \le \rho_0 - \Delta\), which implies \(\rho_0 - \rho(C) \ge \Delta\). Therefore,
\[
\Delta \le 3 \frac{1-\sqrt{k}}{1+\sqrt{k}}.
\]
Solving for \(\sqrt{k}\), we get
\[
\Delta(1+\sqrt{k}) \le 3(1-\sqrt{k}) \implies \Delta + \Delta\sqrt{k} \le 3 - 3\sqrt{k} \implies \sqrt{k}(\Delta+3) \le 3-\Delta.
\]
Hence,
\[
\sqrt{k} \le \frac{3-\Delta}{3+\Delta}.
\]
Squaring both sides yields the final result:
\[
k \le \left( \frac{3-\Delta}{3+\Delta} \right)^2.
\]
The case \(k=0\) is immediate, since the right-hand side is nonnegative.
\end{proof}

We now show two families of copulas approaching the infimum value \eqref{rho_0}.

\begin{ex}
Consider the following hyperbolas:
\[
f_a(u) = \frac{a^2(1 - u)}{(1 - 2a)u + a^2} \hspace{3em} 0 < a < \frac{1}{2}
\]
and the symmetric copulas with $f_a$ as a generator. In this case the minimum admissible value of the parameter is $\theta_m  = - \left( 1 - \dfrac1a \right)^4$:
\[
\rho_a = 12 \iint_S \frac{u v\,du\, dv}{1 + \dfrac{(1-u)(1-v)(a-1)^4}{[(1-2a)u + a^2][(1-2a)v + a^2]}} - 3.
\]
Calculating the limit:
\[
\lim_{a \to 0^+} \rho_a = 12 \iint_S \frac{u v\,dA}{1 + \dfrac{(1-u)(1-v)}{uv}} - 3 = 3\left(1 - \frac{\pi^2}{8}\right) \approx  -0.70110165 \dots
\]
This result can be easily verified numerically (see Table \ref{table1}).

\begin{table}[ht]
	\centering
	\begin{tabular}{l *{5}{c}}
		\toprule
		$a$      & $0.45$    & $0.4$     & $0.35$    & $0.3$     & $0.25$ \\
		$\rho_a$ & $-0.3550$ & $-0.4358$ & $-0.5075$ & $-0.5672$ & $-0.6143$ \\
		\midrule
		$a$      & $0.2$     & $0.15$    & $0.1$     & $0.05$    & $0.01$ \\
		$\rho_a$ & $-0.6496$ & $-0.6744$ & $-0.6902$ & $-0.6986$ & $-0.7010$ \\
		\bottomrule
	\end{tabular}
	\caption{Values of $\rho_a$ as $a \rightarrow 0^+$.}
\label{table1}
\end{table}

\end{ex}

If we enlarge the class of copulas to allow continuous nonincreasing generators that admit finitely many nondifferentiability points on $[0,1]$, the same infimum can be realized by the following piecewise functions.

\begin{ex}
	Let $f_m(u)$ be the following family of continuous functions:
	\[
	f_m(u) = \begin{cases}
		1 & 0 \le u \le \dfrac{m}{m-1}, \\[8pt]
		m\left(1 - \dfrac{1}{u}\right) & \dfrac{m}{m-1} < u \le 1
	\end{cases} \hspace{3em} m<0\,.
	\]
and consider the symmetric copulas $C_m$ generated by $f_m$. Using the minimum admissible value of the parameter for these copulas,  $\theta_{m} = - 1/m^2$, the calculation of $\rho$ is straightforward:

$$
	\rho_m = 12 \iint_S \frac{uv}{1 - \theta_m f_m(u) f_m(v)}\,du\, dv - 3 
		= 12 \iint_S \frac{uv}{1 + \dfrac{f_m(u) f_m(v)}{m^2}}\,du\, dv - 3 
$$

	This is a decreasing function of $m$, so:
\begin{align*}
	\inf(\rho_m) &= \lim_{m \to 0^-} 12 \iint_S \frac{u v\,du\, dv}{1 + \dfrac{f_m(u) f_m(v)}{m^2}} - 3 \\
		&= 12 \iint_S \frac{u v \,du\, dv}{1 + \left(1 - \dfrac{1}{u}\right)\left(1 - \dfrac{1}{v}\right)} - 3 = 3\left(1 - \frac{\pi^2}{8}\right).
	\end{align*}
\end{ex}


\section{A direct perturbation below the previous infimum}


The edge calculation suggests how to change $H$: reduce the slope at $1$, leaving room to increase the factor on most of the interval. We give the details because feasibility has to be checked on both full edges.

\begin{theo}\label{direct}
There exist symmetric copulas with strictly decreasing finite smooth rational generators and $\rho(C)<\rho_0$. This conclusion admits an analytic proof independent of any quadrature or subdivision certificate.
\end{theo}

\begin{proof}
Fix an integer \(k_0 \ge 2\). Define the functions
\[
h(u) = 1 - 6u^{k_0}, \quad J(u) = (1 - u)h(u), \quad A_\tau(u) = 1 - u + \tau J(u), \quad a_\tau(u) = \frac{A_\tau(u)}{u}.
\]
For sufficiently small \(\tau > 0\), the polynomial \(A_\tau\) is strictly positive on \([0, 1)\) and strictly decreasing. We use the symmetric factors \(a_\tau\) in both variables in the copula formula.

To verify feasibility (i.e., that the copula density is nonnegative), introduce \(K = A_\tau - uA'_\tau\) and \(B = A_\tau + K\). The polynomial whose sign controls the density (up to a positive factor of \((uv)^2\)) is
\begin{equation}\label{poly}
Q_\tau = (uv + A_\tau(u)A_\tau(v))(uv + B(u)B(v)) - 2uvK(u)K(v).
\end{equation}

\textbf{Step 1: Feasibility on the edges.}
At \(\tau = 0\), the copula corresponds to \(H = H_1\), and on the upper edge \(v = 1\) we have the exact identity
\[
Q_\tau(u, 1) = u^2\bigl[1 - A'_\tau(1)A'_\tau(u)\bigr].
\]
Since \(A'_\tau(u) = -1 + \tau J'(u)\), expanding the product yields an exact quadratic in \(\tau\) with the factor \(u^2\) preserved:
\[
Q_\tau(u, 1) = u^2\Bigl(\tau\bigl[J'(u) + J'(1)\bigr] - \tau^2 J'(1)J'(u)\Bigr).
\]
We have \(J'(1) = 5\). Moreover, differentiating \(J(u) = (1-u)(1-6u^{k_0})\) gives
\[
J'(u) = -1 + 6u^{k_0} - 6k_0(1 - u)u^{k_0-1}.
\]
The maximum of \(k_0(1 - u)u^{k_0-1}\) for \(u \in [0, 1]\) occurs at \(u = 1 - 1/k_0\) and is bounded by \((1 - 1/k_0)^{k_0-1} \le 1/2\) for \(k_0 \ge 2\). Therefore, \(-4 \le J'(u) \le 5\) for all \(u \in [0, 1]\), which implies \(J'(u) + J'(1) \ge -4 + 5 = 1 > 0\) and \(\bigl|J'(1)J'(u)\bigr| \le 25\). Consequently,
\[
Q_\tau(u, 1) \ge \tau u^2(1 - 25\tau) \ge 0
\]
uniformly for all \(u \in [0, 1]\) whenever \(0 < \tau \le 1/25\). By symmetry, the same nonnegativity holds on the right edge \(u = 1\).

\textbf{Step 2: Feasibility in the interior and corners.}
At \(\tau = 0\), we have \(Q_0(u, v) = 2(1 - u)(1 - v)(2 - u - v + 2uv)\), which is nonnegative on \([0, 1]^2\) and vanishes only along the top and right edges \(\{v = 1\} \cup \{u = 1\}\). Near the corner \((0, 1)\), we have \(\partial_v Q_0(0, 1) = -2\). By continuity, there exist \(\delta \in (0, 1/2)\) and \(\tau_0 > 0\) such that \(\partial_v Q_\tau(u, v) < 0\) on the corner rectangle \(R_1 = [0, \delta] \times [1 - \delta, 1]\) for all \(\tau \in [0, \tau_0]\). Consequently, the minimum of \(Q_\tau\) along each vertical segment in \(R_1\) is attained on the upper edge \(v = 1\), where nonnegativity was established in Step~1. By symmetry, \(Q_\tau \ge 0\) also holds on \(R_2 = [1 - \delta, 1] \times [0, \delta]\) for all sufficiently small \(\tau > 0\).

On the remaining compact part \([\delta, 1] \times \{1\}\) of the top edge, Step~1 gives
\[
\left.\frac{\partial Q_\tau}{\partial \tau}(u, 1)\right|_{\tau=0} = u^2\bigl[J'(u) + J'(1)\bigr] \ge \delta^2 > 0.
\]
By continuity of \(\partial_\tau Q_\tau\), there exist an open neighborhood \(U_1\) of \([\delta, 1] \times \{1\}\) in \([0, 1]^2\) and \(\tau_1 > 0\) such that \(\partial_\tau Q_\tau(u, v) > 0\) for all \((u, v) \in U_1\) and \(\tau \in [0, \tau_1]\). Since \(Q_0 \ge 0\), the Mean Value Theorem in \(\tau\) implies \(Q_\tau(u, v) = Q_0(u, v) + \tau \partial_\tau Q_\xi(u, v) > 0\) on \(U_1\) for all \(\tau \in (0, \tau_1]\). By symmetry, the same holds on an open neighborhood \(U_2\) of \(\{1\} \times [\delta, 1]\).

Finally, the complement \(\Omega = [0, 1]^2 \setminus \bigl(([0, \delta) \times (1 - \delta, 1]) \cup ((1 - \delta, 1] \times [0, \delta)) \cup U_1 \cup U_2\bigr)\) is a compact subset of \([0, 1]^2\) disjoint from \(\{u = 1\} \cup \{v = 1\}\), so \(Q_0\) is strictly positive on \(\Omega\). Since \(Q_\tau \to Q_0\) uniformly on \([0, 1]^2\) as \(\tau \to 0^+\), we have \(Q_\tau > 0\) on \(\Omega\) for all sufficiently small \(\tau > 0\). Combining all regions completes the proof of feasibility.

\textbf{Step 3: The derivative of Spearman's rho.}
Let \(C_\tau(u,v) = \frac{uv}{1 + a_\tau(u)a_\tau(v)}\) be the perturbed copula, where \(a_\tau(u) = a_0(u)(1 + \tau h(u))\). Let \(C_0 = H\) be the original singular copula, and define \(L(u,v) = H(u,v)\left(1 - \frac{H(u,v)}{uv}\right)\) on the interior.

To compute the derivative of Spearman's rho at \(\tau = 0\), we consider the difference quotient:
\[
\frac{\rho(C_\tau) - \rho(C_0)}{\tau} = 12 \iint_{S} \frac{C_\tau(u,v) - C_0(u,v)}{\tau} \, du \, dv.
\]
We wish to pass the limit \(\tau \to 0\) inside the integral. The difference quotient is the expression
\[
\frac{C_\tau(u,v) - C_0(u,v)}{\tau} = \frac{H(u,v)}{\tau} \left( \frac{1 + a_0(u)a_0(v)}{1 + a_\tau(u)a_\tau(v)} - 1 \right).
\]
Substituting \(a_\tau = a_0(1 + \tau h)\) gives
\[
\frac{C_\tau - C_0}{\tau} = -H(u,v) \frac{a_0(u)a_0(v) \left[ h(u) + h(v) + \tau h(u)h(v) \right]}{1 + a_0(u)a_0(v) + \tau a_0(u)a_0(v)[h(u)+h(v)+\tau h(u)h(v)]}.
\]
Using the identity \(\frac{H}{uv} = \frac{1}{1 + a_0(u)a_0(v)}\), we can rewrite the difference quotient as:
\[
\frac{C_\tau - C_0}{\tau} = -H(u,v)\left(1 - \frac{H(u,v)}{uv}\right) \left[ h(u) + h(v) + \mathcal{O}(\tau) \right].
\]
Because \(h(u) = 1 - 6u^{k_0}\) is a bounded polynomial on \([0,1]\), and \(L(u,v) = H(1 - H/(uv))\) is bounded, the difference quotients are uniformly bounded by an integrable function (independent of \(\tau\)). Thus, by the Dominated Convergence Theorem, we may differentiate under the integral sign:
\[
\left. \frac{d}{d\tau} \rho(C_\tau) \right|_{\tau=0} = 12 \iint \lim_{\tau \to 0} \frac{C_\tau - C_0}{\tau} \, du \, dv.
\]
Evaluating the limit gives
\[
\lim_{\tau \to 0} \frac{C_\tau - C_0}{\tau} = -L(u,v)[h(u) + h(v)].
\]
Integrating this with respect to \(u\) and \(v\), and using the symmetry of \(L\) and \(h\) (\(\iint L(u,v)h(u) = \iint L(u,v)h(v)\)), we obtain
\[
\left. \frac{d}{d\tau} \rho(C_\tau) \right|_{\tau=0} = -24 \iint_{[0,1]^2} L(u,v) h(u) \, du \, dv.
\]
Since \(h(u) = 1 - 6u^{k_0}\), this is exactly
\[
\left. \frac{d}{d\tau} \rho(C_\tau) \right|_{\tau=0} = -24 \iint L(u, v)(1 - 6u^{k_0}) \, du \, dv.
\]

\textbf{Step 4: Proving the derivative is negative.}
We choose \(k_0 = 600\) explicitly. Note that \(L = uv t/(1 + t)^2\) with \(t = (1 - u)(1 - v)/(uv)\). On \([1/4, 3/4]^2\) one has \(uv \ge 1/16\) and \(1/9 \le t \le 9\), so \(L \ge \frac{9}{100}\cdot\frac{1}{16} = \frac{9}{1600}\) pointwise. Since \([1/4, 3/4]^2\) has area \(1/4\), we obtain
\[
\iint_{[0,1]^2} L(u,v) \, du \, dv \ge \iint_{[1/4,3/4]^2} L(u,v) \, du \, dv \ge \frac{9}{1600} \cdot \frac{1}{4} = \frac{9}{6400}.
\]
Everywhere on \((0,1)^2\) we have \(L \le uv/4\), so the negative contribution from the edge is bounded by
\[
6 \iint_{[0,1]^2} u^{k_0} L(u,v) \, du \, dv \le \frac{3}{4(k_0+2)} = \frac{3}{2408} < \frac{9}{6400} \quad \text{at } k_0 = 600.
\]
The displayed derivative is therefore strictly negative.

\textbf{Step 5: Conclusion.}
Fix this \(k_0\) and then take \(\tau > 0\) small. Finally, apply the affine change in Lemma~\ref{change} with \(\epsilon > 0\) small. The resulting finite rational factors retain strict decrease, and convergence of rho preserves the strict inequality \(\rho(C) < \rho_0\).
\end{proof}

\section{A determinant obstruction to contact with the lower bound}\label{sec:contact}

Write $W(u,v)=(u+v-1)_+$ for the Fr\'echet--Hoeffding lower bound and let
$T=\{(u,v)\in(0,1)^2:u+v>1\}$. Every copula satisfies $C\ge W$.
For $C\in\overline{\F_-}$, the uniform closure of the admissible class, the quotient
\[
 R_C(u,v)=\frac{uv}{C(u,v)}-1
\]
is consequently defined throughout $T$. This transformation turns separability into a constraint on the geometry of the contact set $E=\{(u,v)\in T:C(u,v)=W(u,v)\}$.

\begin{theo}[Contact with the lower bound]\label{thm:contact}
For each $C\in\overline{\F_-}$, the set $E$
contains no four vertices of a nondegenerate axis-parallel rectangle. In particular,
$E$ has planar Lebesgue measure zero.
\end{theo}
\begin{proof}
Choose \(u_1 < u_2\) and \(v_1 < v_2\) with \((u_1, v_1) \in T\). If \(C \in \F_-\), the quotient is
\[
R_C(u, v) = \frac{uv}{C(u, v)} - 1.
\]
Because the copula has a separable denominator \(C(u,v) = \frac{uv}{1+a(u)b(v)}\), this simplifies to
\[
R_C(u_i, v_j) = a(u_i)b(v_j).
\]
Evaluating this on a \(2 \times 2\) grid yields the matrix
\[
[R_C(u_i,v_j)]_{i,j=1}^2 = \begin{pmatrix} a(u_1)b(v_1) & a(u_1)b(v_2) \\ a(u_2)b(v_1) & a(u_2)b(v_2) \end{pmatrix}.
\]
This is an outer product of two vectors. Computing its determinant gives
\[
\det [R_C(u_i,v_j)]_{i,j=1}^2 = a(u_1)a(u_2)b(v_1)b(v_2) - a(u_1)a(u_2)b(v_1)b(v_2) = 0.
\]
At the four fixed points in \(T\), we have \(W > 0\). Because \(C \ge W\), the quotient \(R_C\) is well-defined. Uniform convergence of copulas \(C_n \to C\) entails pointwise convergence of the four quotients \(R_{C_n} \to R_C\). Since the determinant is a continuous function of its entries, the limit preserves the identity:
\begin{equation}\label{eq:minor}
 \det [R_C(u_i,v_j)]_{i,j=1}^2 = 0 \quad \text{for every } C \in \overline{\F_-}.
\end{equation}

On \(T\), the quotient for the Fr\'echet--Hoeffding lower bound \(W(u,v) = u+v-1\) is
\[
R_W(u, v) = \frac{uv}{u+v-1} - 1 = \frac{uv - (u+v-1)}{u+v-1} = \frac{(1-u)(1-v)}{u+v-1}.
\]
The two-by-two Cauchy determinant formula (obtained by bringing two fractions to a common denominator) gives
\begin{equation}\label{eq:cauchy}
 \det[R_W(u_i,v_j)]_{i,j=1}^2
 =\frac{(1-u_1)(1-u_2)(1-v_1)(1-v_2)(u_2-u_1)(v_2-v_1)}
        {\prod_{i,j=1}^2(u_i+v_j-1)}.
\end{equation}
Since \(u_1 < u_2\) and \(v_1 < v_2\), all terms in the numerator are strictly positive. Because \((u_i, v_j) \in T\), the denominator is also strictly positive. Thus, the determinant is strictly positive:
\[
\det[R_W(u_i,v_j)]_{i,j=1}^2 > 0.
\]
If a copula \(C \in \overline{\F_-}\) were to equal \(W\) at all four points, then \(R_C\) would equal \(R_W\) at those points. Equation \eqref{eq:minor} would force the determinant to be zero, while Equation \eqref{eq:cauchy} would force it to be strictly positive. This is a contradiction. Therefore, no such rectangle can exist.

For the measure assertion, let \(E_v = \{u : (u,v) \in E\}\) be the horizontal slice and \(E^u = \{v : (u,v) \in E\}\) be the vertical slice. We consider the indicator function \(\mathbf{1}_E(u,v)\) and write
\[
|E_{v_1} \cap E_{v_2}| = \int_0^1 \mathbf{1}_E(u, v_1) \mathbf{1}_E(u, v_2) \dd u.
\]
Integrating this over \(v_1\) and \(v_2\) and applying Tonelli's theorem to swap the order of integration, we obtain
\begin{align*}
\int_0^1 \int_0^1 |E_{v_1} \cap E_{v_2}| \dd v_1 \dd v_2 
&= \int_0^1 \int_0^1 \left( \int_0^1 \mathbf{1}_E(u, v_1) \mathbf{1}_E(u, v_2) \dd u \right) \dd v_1 \dd v_2 \\
&= \int_0^1 \left( \int_0^1 \mathbf{1}_E(u, v_1) \dd v_1 \right) \left( \int_0^1 \mathbf{1}_E(u, v_2) \dd v_2 \right) \dd u \\
&= \int_0^1 |E^u|^2 \dd u.
\end{align*}
If \(|E| > 0\), then the set \(E\) has positive area. By Tonelli's theorem, the integral of the squared lengths of the vertical sections is strictly positive, so \(\int_0^1 |E^u|^2 \dd u > 0\). This implies there exists a set of positive measure where \(|E^u| > 0\). 

Since the diagonal \(v_1 = v_2\) has measure zero, we can choose two distinct heights \(v_1 \neq v_2\) such that their horizontal sections have an intersection of positive length, i.e., \(|E_{v_1} \cap E_{v_2}| > 0\). Taking two distinct abscissae \(u_1 < u_2\) in that intersection supplies the four points of a nondegenerate rectangle in \(E\), which we just proved is impossible. Thus, we must have \(|E| = 0\).
\end{proof}

\begin{figure}[htbp]
\centering
\begin{minipage}[c]{.48\linewidth}\centering
\begin{tikzpicture}[x=4.45cm,y=4.05cm,font=\small]
\fill[geomteal!12] (0,1)--(1,1)--(1,0)--cycle;
\draw[black!45] (0,1)--(1,1)--(1,0);
\draw[->] (0,0)--(1.10,0) node[right] {$u$};
\draw[->] (0,0)--(0,1.09) node[above] {$v$};
\draw[dashed,black!65] (0,1)--(1,0);
\node[below left] at (0,0) {$0$};
\node[below] at (1,0) {$1$}; \node[left] at (0,1) {$1$};
\foreach \a/\b in {.6/{3/5},.8/{4/5}}{
\draw[black!35,dotted] (\a,0)--(\a,.60) (0,\a)--(.60,\a);
\node[below] at (\a,0) {$\scriptstyle\b$};
\node[left] at (0,\a) {$\scriptstyle\b$};}
\draw[geomrust,thick] (.6,.6) rectangle (.8,.8);
\foreach \x in {.6,.8}{\foreach \y in {.6,.8}{\fill[geomrust] (\x,\y) circle[radius=1.8pt];}}
\node[geomteal] at (.3,.89) {$T$};
\end{tikzpicture}
\end{minipage}\hfill
\begin{minipage}[c]{.48\linewidth}
At the four marked points,
\[
 [R_W(u_i,v_j)]=
 \begin{pmatrix}4/5&1/5\\[2pt]1/5&1/15\end{pmatrix}.
\]
Its determinant is $1/75$. Every copula in $\overline{\F_-}$ has zero transformed determinant on the same grid.
\end{minipage}
\caption{Four simultaneous contacts would force the transformed matrices of $C$ and $W$ to agree. The shaded open triangle is the region where $W>0$ inside the square.}
\label{fig:minor}
\end{figure}

\begin{coro}\label{cor:qualitative}
The unrestricted infimum satisfies $\rho_*>-1$.
\end{coro}
\begin{proof}
The uniform closure $\overline{\F_-}$ is compact, and $\rho$ is continuous there. Take a minimizer $C_*$ in the closure. The integrand $C_*-W$ is nonnegative on the square and strictly positive almost everywhere in $T$ by Theorem~\ref{thm:contact}. Therefore
\[
 \rho_*+1=12\iint_{S}(C_*-W)>0 .\qedhere
\]
\end{proof}
One nonzero minor already excludes $W$ from the closure. Allowing the rectangle to vary yields the stronger conclusion about the contact set. We next obtain a numerical lower bound by integrating the four-point identity over a family of rectangles with one corner on the antidiagonal.

\section{A universal gap above countermonotonicity}
Let $(U,V)$ have copula $C$, and write $Z=U+V-1$. Uniform margins give $\E Z=0$, $\E(UV)=\iint C$ by Fubini, and
\begin{equation}\label{variance}
 1+\rho(C)=6\E Z^2 .
\end{equation}
The denominator in \eqref{fam} implies a restriction on the distribution of $Z$. We first prove that restriction; symmetry is not required.

\begin{pro}[An integrated four-point inequality]\label{four}
For every $1/3\le s<1$,
\begin{equation}\label{moment}
 \frac{1+s}{s}\E Z_+ + \frac{1}{(1-s)^3}\E(Z-s)_+\ \ge\ \frac16 .
\end{equation}
\end{pro}

\begin{figure}[htbp]
\centering
\begin{tikzpicture}[x=5cm,y=4cm,font=\small]
\fill[geomteal!17] (0,0) rectangle (.38,.62);
\fill[geomrust!20] (.69,.81) rectangle (1,1);
\draw[black!50] (0,1)--(1,1)--(1,0);
\draw[->] (0,0)--(1.10,0) node[right] {$u$};
\draw[->] (0,0)--(0,1.1) node[above] {$v$};
\draw[dashed,black!60] (0,1)--(1,0);
\draw[dotted,black!75] (.5,1)--(1,.5);
\draw[black!70,thick] (.38,.62) rectangle (.69,.81);
\foreach \x in {.38,.69}{\foreach \y in {.62,.81}{\fill (\x,\y) circle[radius=1.6pt];}}
\draw[black!40, densely dotted] (.38,0)--(.38,.62) (.69,0)--(.69,.62) (0,.62)--(.38,.62) (0,.81)--(.38,.81);
\node[below] at (.38,0) {$t$}; \node[below] at (.69,0) {$x$};
\node[left] at (0,.62) {$1-t$}; \node[left] at (0,.81) {$y$};
\node[below left] at (0,0) {$0$}; \node[below] at (1,0) {$1$}; \node[left] at (0,1) {$1$};
\node[geomteal] at (.19,.30) {$h$}; \node[geomrust] at (.85,.91) {$d$};
\end{tikzpicture}
\caption{The rectangle in Proposition~\ref{four}, drawn for $t=0.38$ and $s=1/2$. Its opposite vertices lie on $u+v=1$ (dashed) and $u+v=1+s$ (dotted). The southwest and northeast shaded rectangles have probabilities $h=C(t,1-t)$ and $d=C(x,y)-s$, respectively.}
\label{fig:moment}
\end{figure}
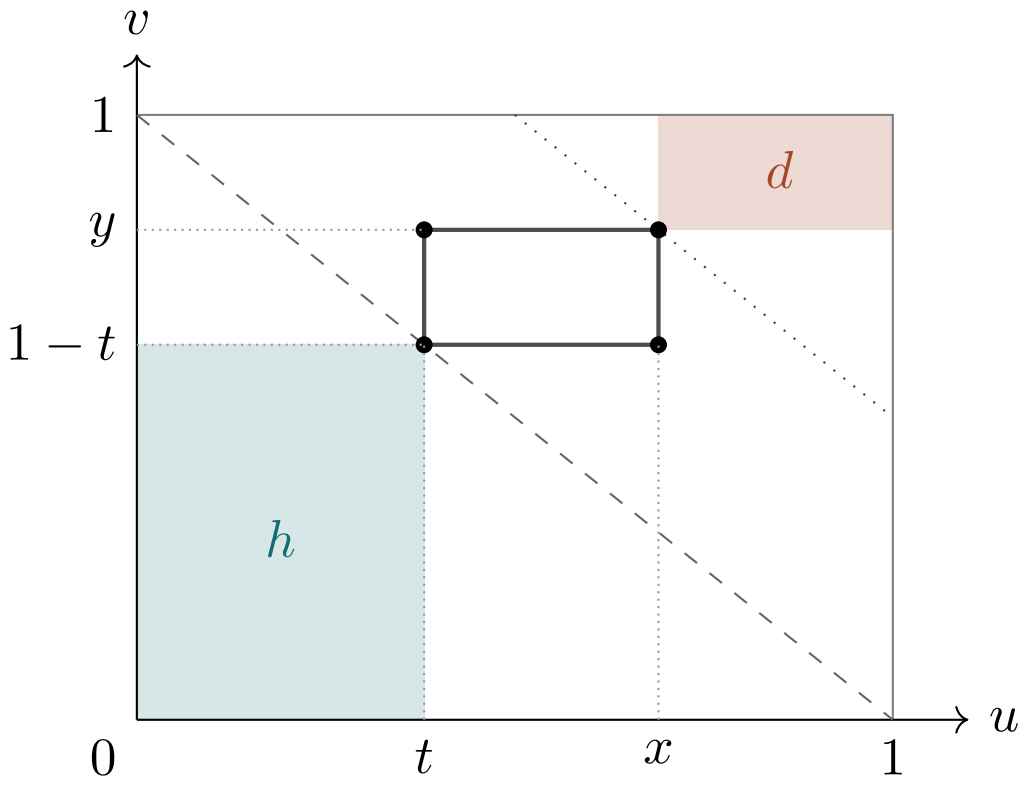

\begin{proof}
\textbf{Step 1: Notation and basic facts.}
Let $(U,V)$ have copula $C\in\F_-$, so $C(u,v)=uv/(1+a(u)b(v))$ with
nonnegative factors, hence $0\le C(u,v)\le uv$ on the open square. Put
\[
 R(u,v)=\frac{uv}{C(u,v)}-1=a(u)b(v)\ \ge 0 .
\]
Because $C\le uv$, we have $R\ge 0$; we also have
$R(u,v)<\infty$ on the open square and $R\to\infty$ only where $C\to0$.
Uniform margins give $\E Z=0$, and by \eqref{variance},
$1+\rho(C)=6\E Z^2$.

Fix $0<t<1$ and $1/3\le s<1$, and set
\[
 x=t+s(1-t),\qquad y=1-t+st,\qquad k_t=t(1-t).
\]
Note the elementary identities
\begin{equation}\label{eq:idxy}
 x=s+t(1-s),\qquad y=(1-t)(1-s)+s,
\end{equation}
\begin{equation}\label{eq:sumprod}
 x+y=1+s,\qquad xy=s+k_t(1-s)^2,
\end{equation}
the last obtained by expanding $xy$ and using $t^2+(1-t)^2=1-2k_t$. Also
\begin{equation}\label{eq:cross}
 x+(1-t)-1=s(1-t)\ge0,\qquad t+y-1=st\ge0 .
\end{equation}

\textbf{Step 2: The quantities $h$ and $d$.}
Define
\[
 h=C(t,1-t),\qquad d=\Pr(U>x,\ V>y).
\]
By the quadrant identity $\Pr(U>x,V>y)=1-x-y+C(x,y)$ and
\eqref{eq:sumprod},
\begin{equation}\label{eq:ddef}
 d=1-(1+s)+C(x,y)=C(x,y)-s .
\end{equation}
Since $C\le uv$, \eqref{eq:ddef} and \eqref{eq:sumprod} give
\begin{equation}\label{eq:dupper}
 d=C(x,y)-s\le xy-s=k_t(1-s)^2 .
\end{equation}
Also $d\ge0$: indeed $(x,y)\in S$ and $C\ge0$ give $C(x,y)\ge0$,
while $C(x,y)\ge(x+y-1)_+=s$ by \eqref{eq:sumprod}--\eqref{eq:cross};
hence $d\ge0$. Thus
\begin{equation}\label{eq:dbounds}
 0\le d\le k_t(1-s)^2 .
\end{equation}

\textbf{Step 3: The four-point identity.}
The four points are (see Figure \ref{fig:moment})
\[
 (t,1-t),\quad (x,y),\quad (x,1-t),\quad (t,y).
\]
Because $R=a(u)b(v)$ is a product of one-variable factors, the $2\times2$
matrix of $R$ on any axis-parallel rectangle has rank one, so
\begin{equation}\label{eq:fourpoint}
 R(t,1-t)\,R(x,y)=R(x,1-t)\,R(t,y).
\end{equation}

\textbf{Step 4: Bounding the cross-point factors.}
By the Fr\'echet lower bound and \eqref{eq:cross},
\[
 C(x,1-t)\ge\bigl(x+(1-t)-1\bigr)_+=s(1-t),
\]
\[
 C(t,y)\ge\bigl(t+y-1\bigr)_+=st .
\]
Since $R(u,v)=uv/C(u,v)-1$ and $C\le uv$ makes $R\ge0$, replacing $C$
by a smaller positive lower bound can only increase the quotient $uv/C$,
hence increase $R$:
\[
 R(x,1-t)=\frac{x(1-t)}{C(x,1-t)}-1
 \le\frac{x(1-t)}{s(1-t)}-1=\frac{x}{s}-1 .
\]
Using $x=s+t(1-s)$ from \eqref{eq:idxy},
\begin{equation}\label{eq:Rx1t}
 R(x,1-t)\le\frac{s+t(1-s)}{s}-1=\frac{t(1-s)}{s}.
\end{equation}
Likewise
\[
 R(t,y)=\frac{ty}{C(t,y)}-1\le\frac{ty}{st}-1=\frac{y}{s}-1,
\]
and using $y=1-t+st$,
\begin{equation}\label{eq:Rty}
 R(t,y)\le\frac{1-t+st}{s}-1=\frac{(1-t)(1-s)}{s}.
\end{equation}

\textbf{Step 5: Plugging into the four-point identity.}
We compute the four factors in the four-point identity:
\begin{itemize}
\item $R(t,1-t)=\dfrac{t(1-t)}{h}-1=\dfrac{k_t-h}{h}$,
      since $h=C(t,1-t)$ and \(t(1-t)=k_t\).
\item $R(x,y)=\dfrac{xy}{C(x,y)}-1
      =\dfrac{s+k_t(1-s)^2}{s+d}-1
      =\dfrac{k_t(1-s)^2-d}{s+d}$,
      using \(xy=s+k_t(1-s)^2\) and \(C(x,y)=s+d\).
\end{itemize}
Substituting these two expressions and the bounds from Step 4 into the four-point identity \(R(t,1-t)R(x,y) \le R(x,1-t)R(t,y)\):
\[
 \frac{k_t-h}{h}\cdot\frac{k_t(1-s)^2-d}{s+d}
 \ \le\ \frac{t(1-s)}{s}\cdot\frac{(1-t)(1-s)}{s}
 =\frac{k_t(1-s)^2}{s^2}.
\]
Multiply both sides by \(h(s+d)\ge0\):
\[
 (k_t-h)\bigl(k_t(1-s)^2-d\bigr)
 \ \le\ h\,k_t\frac{s+d}{s^2}(1-s)^2 .
\]
Divide by \((1-s)^2>0\):
\begin{equation}\label{eq:mainineq}
 (k_t-h)\left(k_t-\frac{d}{(1-s)^2}\right)\le \frac{h\,k_t(s+d)}{s^2}.
\end{equation}

\textbf{Step 6: Solving for \(h\).}
Expand the left side of \eqref{eq:mainineq}:
\[
 k_t^2-k_t\frac{d}{(1-s)^2}-h k_t+h\frac{d}{(1-s)^2}
 \le \frac{h\,k_t(s+d)}{s^2}.
\]
Move all \(h\)-terms to the right:
\begin{equation}\label{eq:hineq}
 k_t^2-k_t\frac{d}{(1-s)^2}
 \le h\Bigl[k_t-\frac{d}{(1-s)^2}+\frac{k_t(s+d)}{s^2}\Bigr].
\end{equation}
Bring the bracketed term to a common denominator of \(s^2\):
\[
 k_t-\frac{d}{(1-s)^2}+\frac{k_t(s+d)}{s^2}
 =\frac{k_t(s^2+s)+d\bigl(k_t-s^2/(1-s)^2\bigr)}{s^2}.
\]
Introduce \(T=s^2\bigl(k_t-d/(1-s)^2\bigr)\ge0\). The left side of \eqref{eq:hineq} is
\[
 k_t\Bigl(k_t-\frac{d}{(1-s)^2}\Bigr)=\frac{k_t T}{s^2}.
\]
Multiplying the inequality by \(s^2\) yields:
\[
 k_t T \le h \Bigl[ k_t(s^2+s)+d\bigl(k_t-\frac{s^2}{(1-s)^2}\bigr) \Bigr].
\]
Since \(k_t\le1/4\) and \(s\ge1/3\), we have
\[
 \frac{s^2}{(1-s)^2}=\Bigl(\frac{s}{1-s}\Bigr)^2
 \ge\Bigl(\frac{1/3}{2/3}\Bigr)^2=\frac14\ge k_t.
\]
Therefore \(d\bigl(k_t-s^2/(1-s)^2\bigr)\le0\). 
Dropping this nonpositive term from the right side increases the right side:
\[
 k_t T \le h \Bigl[ k_t(s^2+s)-d\bigl[s^2/(1-s)^2-k_t\bigr] \Bigr]
 \le h\,k_t(s^2+s).
\]
Hence
\[
 h\ \ge\ \frac{k_t T}{k_t(s^2+s)}
 =\frac{T}{s(1+s)}.
\]
Since \(T=s^2\bigl(k_t-d/(1-s)^2\bigr)\),
\begin{equation}\label{eq:hbound}
 h\ \ge\ \frac{s^2}{s(1+s)}\Bigl(k_t-\frac{d}{(1-s)^2}\Bigr)
 =\frac{s}{1+s}\Bigl(k_t-\frac{d}{(1-s)^2}\Bigr).
\end{equation}
This is the pointwise lower bound on \(h=C(t,1-t)\).

\textbf{Step 7: Integrating in \(t\).}
Integrate \eqref{eq:hbound} over \(t\in(0,1)\):
\begin{equation}\label{eq:integrated}
 \int_0^1 h(t)\dd t
 \ \ge\ \frac{s}{1+s}\int_0^1 k_t\dd t
 -\frac{s}{1+s}\cdot\frac{1}{(1-s)^2}\int_0^1 d(t)\dd t .
\end{equation}
We identify the three integrals.
\begin{itemize}
\item \(\displaystyle\int_0^1 k_t\dd t=\int_0^1 t(1-t)\dd t=\frac16\).

\item \(\displaystyle\int_0^1 h(t)\dd t=\int_0^1 C(t,1-t)\dd t\).
For fixed \((U,V)\), the indicator
\(\mathbf 1\{U\le t,\ V\le1-t\}\) equals \(1\) exactly when \(t\ge U\) and
\(t\le 1-V\), i.e.\ when \(U\le t\le 1-V\). This interval is nonempty (with
length \(1-V-U\)) iff \(U+V\le1\), i.e.\ \(Z\le0\); its length is
\((1-U-V)_+=(-Z)_+\). Hence
\[
 \int_0^1 C(t,1-t)\dd t
 =\int_0^1\E\,\mathbf 1\{U\le t,\ V\le1-t\}\dd t
 =\E(-Z)_+ .
\]
Since \(\E Z=0\), we have \(\E(-Z)_+=\E Z_+\). Thus
\(\int_0^1 h\dd t=\E Z_+\).

\item \(\displaystyle\int_0^1 d(t)\dd t
 =\int_0^1\Pr(U>x(t),\ V>y(t))\dd t\).
For fixed \((U,V)\), the condition \(U>x(t)\) and \(V>y(t)\) with
\(x=t+s(1-t)\), \(y=1-t+st\) is equivalent, solving for \(t\), to
\[
 \frac{1-V}{1-s}<t<\frac{U-s}{1-s}.
\]
Indeed \(U>t+s(1-t)=s+t(1-s)\) gives \(t<(U-s)/(1-s)\), and
\(V>1-t+st=(1-t)+st\) gives \(t>(1-V)/(1-s)\). The interval is nonempty
(with length \(\bigl((U-s)-(1-V)\bigr)/(1-s)\)) iff \(U+V-1>s\), i.e.\
\(Z>s\); its length is \((Z-s)_+/(1-s)\). Hence
\[
 \int_0^1 d(t)\dd t
 =\E\frac{(Z-s)_+}{1-s}
 =\frac{1}{1-s}\E(Z-s)_+ .
\]
\end{itemize}
Substituting these three evaluations into \eqref{eq:integrated}:
\[
 \E Z_+
 \ \ge\ \frac{s}{1+s}\cdot\frac16
 -\frac{s}{1+s}\cdot\frac{1}{(1-s)^2}\cdot\frac{1}{1-s}\E(Z-s)_+ .
\]
Multiply by \(\frac{1+s}{s}\):
\[
 \frac{1+s}{s}\E Z_+
 \ \ge\ \frac16-\frac{1}{(1-s)^3}\E(Z-s)_+ .
\]
Rearranging gives exactly the moment inequality:
\[
 \frac{1+s}{s}\,\E Z_+ + \frac{1}{(1-s)^3}\,\E(Z-s)_+ \ \ge\ \frac16.
\]
This completes the proof.
\end{proof}

\begin{theo}[Explicit lower bound]\label{lower}
For the full class, including asymmetric factors,
\[
 \rho_*\ \ge\ -1+\frac{432688375}{5025836184}
 =-0.91390718695\ldots .
\]
\end{theo}
\begin{proof}
Let
\[
 A=\frac{1+s}{s},\qquad B=\frac{1}{(1-s)^3},\qquad r=\frac{s}{A+B}.
\]
Note that \(A,B,r>0\). We will prove that for every real \(z\),
\begin{equation}\label{majorant}
 A z_++B(z-s)_+\le\frac{(z+Ar)^2}{4r}.
\end{equation}

\textbf{Step 1: The left-hand side as a piecewise maximum.}
Recall that \(z_+=\max(z,0)\). The left-hand side is
\[
 \Phi(z) := A z_+ + B(z-s)_+.
\]
We evaluate \(\Phi\) in three regions:
\begin{itemize}
\item If \(z\le0\): \(z_+=0\) and \((z-s)_+=0\), so \(\Phi(z)=0\).
\item If \(0<z\le s\): \(z_+=z\) and \((z-s)_+=0\), so \(\Phi(z)=Az\).
\item If \(z>s\): \(z_+=z\) and \((z-s)_+=z-s\), so
\[
 \Phi(z)=Az+B(z-s)=Az+Bz-Bs=(A+B)z-Bs.
\]
\end{itemize}
Thus \(\Phi\) is the maximum of the three affine functions \(0\), \(Az\), and \((A+B)z-Bs\):
\[
 \Phi(z)=\max\{0,\;Az,\;(A+B)z-Bs\}.
\]
Since \(A,B>0\), these three lines are increasing, with slopes \(0<A<A+B\). The line \(Az\) lies above \(0\) exactly for \(z>0\); the line \((A+B)z-Bs\) lies above \(Az\) exactly when
\[
 (A+B)z-Bs\ge Az \iff Bz\ge Bs\iff z\ge s.
\]
So the maximum switches from \(0\) to \(Az\) at \(z=0\), and from \(Az\) to \((A+B)z-Bs\) at \(z=s\), consistent with the piecewise evaluation above.

\textbf{Step 2: Completion of the square for each branch.}
Let \(F(z):=\dfrac{(z+Ar)^2}{4r}\). We verify \(F(z)\ge\Phi(z)\) by checking \(F\ge0\), \(F\ge Az\), and \(F\ge(A+B)z-Bs\) separately. Since \(F\) is a convex parabola and \(\Phi\) is the maximum of three lines, it suffices to show \(F\) lies above each of the three lines; then it lies above their pointwise maximum.

\textit{(i) Against \(0\):}
\[
 F(z)-0=\frac{(z+Ar)^2}{4r}\ge0.
\]

\textit{(ii) Against \(Az\):}
\[
 F(z)-Az=\frac{(z+Ar)^2-4rAz}{4r}
 =\frac{z^2-2Ar\,z+A^2r^2}{4r}
 =\frac{(z-Ar)^2}{4r}\ge0.
\]

\textit{(iii) Against \((A+B)z-Bs\):}
\[
 F(z)-\bigl((A+B)z-Bs\bigr)
 =\frac{(z+Ar)^2-4r\bigl((A+B)z-Bs\bigr)}{4r}.
\]
Expand the numerator:
\[
 z^2+2Ar\,z+A^2r^2-4r(A+B)z+4rBs.
\]
Now use the definition of \(r\): since \(r=\frac{s}{A+B}\), we have \((A+B)r=s\), hence
\[
 4r(A+B)z=4sz.
\]
So the linear term becomes
\[
 2Ar\,z-4sz=2Ar\,z-4(A+B)r\,z=-2Ar\,z-4Br\,z=-2(A+2B)r\,z.
\]
The constant term is
\[
 A^2r^2+4rBs=A^2r^2+4rB(A+B)r=A^2r^2+4ABr^2+4B^2r^2=(A+2B)^2r^2,
\]
where we used \(s=(A+B)r\) again. Therefore the numerator is
\[
 z^2-2(A+2B)r\,z+(A+2B)^2r^2=\bigl(z-(A+2B)r\bigr)^2.
\]
Hence
\[
 F(z)-\bigl((A+B)z-Bs\bigr)=\frac{\bigl(z-(A+2B)r\bigr)^2}{4r}\ge0.
\]

Combining (i)--(iii), for every real \(z\),
\[
 F(z)\ge\max\{0,\;Az,\;(A+B)z-Bs\}=\Phi(z)=Az_++B(z-s)_+,
\]
which proves \eqref{majorant}.

\textbf{Step 3: Taking expectations.}
Apply \eqref{majorant} with the random variable \(Z=U+V-1\), and take expectations:
\begin{equation}\label{exp-majorant}
 A\,\E Z_+ + B\,\E(Z-s)_+
 \le \frac{1}{4r}\,\E\bigl[(Z+Ar)^2\bigr].
\end{equation}
Expand the square on the right:
\[
 \E\bigl[(Z+Ar)^2\bigr]=\E\bigl[Z^2+2Ar\,Z+A^2r^2\bigr]
 =\E Z^2+2Ar\,\E Z+A^2r^2.
\]
Since the margins are uniform, \(\E Z=0\) (as shown earlier: \(\E Z=\E U+\E V-1=\frac12+\frac12-1=0\)). Therefore
\[
 \E\bigl[(Z+Ar)^2\bigr]=\E Z^2+A^2r^2,
\]
and \eqref{exp-majorant} becomes
\begin{equation}\label{exp-majorant2}
 A\,\E Z_+ + B\,\E(Z-s)_+\le\frac{\E Z^2+A^2r^2}{4r}
 =\frac{\E Z^2}{4r}+\frac{A^2r}{4}.
\end{equation}

\textbf{Step 4: Using the moment inequality and the variance identity.}
The integrated four-point inequality states that for every \(1/3\le s<1\),
\[
 \frac{1+s}{s}\,\E Z_++\frac{1}{(1-s)^3}\,\E(Z-s)_+\ge\frac16.
\]
By the definitions of \(A\) and \(B\), the left-hand side is exactly \(A\,\E Z_++B\,\E(Z-s)_+\). So
\[
 A\,\E Z_++B\,\E(Z-s)_+\ge\frac16.
\]
Combining this lower bound with \eqref{exp-majorant2} gives
\[
 \frac16\le\frac{\E Z^2}{4r}+\frac{A^2r}{4}.
\]
Multiply by \(4r\):
\[
 \frac{2r}{3}\le\E Z^2+A^2r^2,
\]
i.e.
\[
 \E Z^2\ge\frac{2r}{3}-A^2r^2.
\]
Now use the variance identity \eqref{variance}. Then
\[
 1+\rho(C)=6\,\E Z^2\ge 6\left(\frac{2r}{3}-A^2r^2\right)=4r-6A^2r^2.
\]
Hence
\[
 \rho(C)\ge -1+4r-6A^2r^2.
\]

\textbf{Step 5: The rational choice.}
Take \(s=7/12\). Then \(1-s=5/12\), so
\[
 A=\frac{1+s}{s}=\frac{19/12}{7/12}=\frac{19}{7},
 \qquad
 B=\frac{1}{(1-s)^3}=\frac{1}{(5/12)^3}=\frac{1728}{125}.
\]
Then
\[
 A+B=\frac{19}{7}+\frac{1728}{125}=\frac{14471}{875},
\]
so
\[
 r=\frac{s}{A+B}=\frac{7/12}{14471/875}=\frac{7}{12}\cdot\frac{875}{14471}=\frac{6125}{173652}.
\]
Substituting into the bound gives
\[
 \rho(C)\ge -1+4\cdot\frac{6125}{173652}-6\left(\frac{19}{7}\right)^2\left(\frac{6125}{173652}\right)^2.
\]
A direct evaluation of the rational expression yields
\[
 \rho(C)\ge -1+\frac{432688375}{5025836184}
 =-0.91390718\ldots
\]
This bound holds for every copula in the class, hence in particular for the infimum \(\rho_*\). It gives a uniform obstruction to approaching the countermonotone copula \(W\), whose $\rho$ is \(-1\).
\end{proof}


\section{A family of copulas with low \texorpdfstring{\(\rho\)}{rho}}\label{sec:low-rho}


The example gives the stronger upper endpoint for $\rho_*$.  Computations only use integer and rational arithmetic.
\vspace{1em}

Write $B_{j,n}(w)=\binom{n}{j} w^j(1-w)^{n-j}$ and define
\begin{align*}
 A(w)&=10^{-5}\sum_{j=0}^8 c_j B_{j,8}(w),\\
 (c_0,\ldots,c_8)&=(134021,115065,95075,79680,55282,37016,25038,8179,0),\\
 w(u)&=10^{-5}+(1-10^{-5})u,\qquad a(u)=b(u)=A(w(u))/w(u).
\end{align*}
\begin{theo}\label{upper}
These finite rational factors give a copula with strictly positive density in the open square and
\[
 \rho(C)\le -\frac{126551698560681}{167772160000000}
 =-0.75430690\ldots .
\]
\end{theo}
\begin{proof}
The coefficients decrease strictly to zero, so $A'(w)<0$, $A(w)>0$ on $[0,1)$ and $A(1)=0$. First take the unshifted factor $A(u)/u$. Use \eqref{poly} with $A$ in place of $A_\tau$. Its Bernstein coefficients after subdivision are nonnegative on 94 terminal rectangles of depth at most six. The exact procedure is given below. It follows that the unshifted function is a copula. Lemma~\ref{change} now gives the finite example. In the open square its first elasticity is reduced by a factor strictly less than one. The affine interpolation in the proof of the lemma has one strictly positive endpoint, and so gives strictly positive density. The upper sum below is evaluated for the finite, shifted example itself.
\end{proof}

\subsection{Exact verification of admissibility and the \texorpdfstring{\(\rho\)}\  \ bound}
For a univariate polynomial $p$ let $(p\otimes p)(u,v)=p(u)p(v)$. 
Write the unshifted factor as $A/W$ and its negative logarithmic-coordinate derivative $-u(A/W)'$ as $K/W$. 
For the smooth rational example we take $W=u$, $A=A(u)$, and $K=A-uA'$. 
Set $B=A+K$. The polynomial to be checked is
\[
 W^2\otimes W^2+(WA)\otimes(WA)+(WB)\otimes(WB)
 +(AB)\otimes(AB)-2(WK)\otimes(WK).
\]
This is \eqref{density} multiplied, at the level of its numerator $P$, by $W(u)^2W(v)^2$. The bidegree is $(16,16)$.

The certificate uses $B_{i,n}B_{j,m}=\binom ni\binom mj B_{i+j,n+m}/\binom{n+m}{i+j}$. Each tensor factor is elevated to the common degree $D$ using the coefficient at $i$,
\[
 \sum_j p_j \binom nj\binom{D-n}{i-j}\big/\binom Di ,
\]
with out-of-range binomials equal to zero. A rectangle passes if its smallest coefficient satisfies the stated sign test. Otherwise cut both axes at their midpoints using de Casteljau averaging. Nonnegative Bernstein basis functions sum to one, so the tests imply the desired signs on the entire square.

For the integral choose $n_0=8192$ and $m_0=10^7$. At the grid nodes let $g_i=\lfloor m_0 a(i/n_0)\rfloor$. Because every copula is coordinatewise nondecreasing and rounding the factors down increases $C$, an upper bound on its $\rho$ is
\[
 -3+\frac{12}{m_0 n_0^2}\sum_{i,j=1}^{n_0}
 \left\lceil\frac{ij m_0^3}{n_0^2(m_0^2+g_i g_j)}\right\rceil .
\]
This expression gives exactly the fraction reported in Theorem \ref{upper}. The included standard-library Python file \texttt{certificate.py} in Appendix A executes the sign tests and the rounded upper sums for this example. Its recorded output is included for comparison:

{\small
\begin{verbatim}
Rational example: 94 terminal rectangles, depth 6; 
all Bernstein coefficients >= 0.
Rational normalization: f(0)=g(0)=1; f(1)=g(1)=0 exactly.
Exact identity h(u)=kappa*f(u) and theta=-kappa^2 verified; the copula is unchanged.
Auxiliary h(0)=kappa approximately 134019.483517105; 
theta approximately -17961221962.191608.
Rational rho upper bound: -126551698560681/167772160000000 = -0.754306903843
All exact checks passed.
\end{verbatim}
}


\section{Nonattainment and the remaining extremal problem}


\begin{theo}\label{improve}
For every $C\in\F_-$ there is $\widetilde C\in\F_-$ with $\widetilde C\le C$ pointwise and $\rho(\widetilde C)<\rho(C)$. If $C$ has equal factors, the new factors may be taken equal. Smoothness and strict decrease, when present, can be preserved.
\end{theo}
\begin{proof}
In \eqref{density},
\[
 P(0,v)=(1+a(0)b(v))(1+a(0)(b(v)-vb'(v)))\ge1.
\]
By continuity $P\ge1/2$ on a strip $0\le u\le\delta$. Choose a nonnegative smooth nonincreasing function $\eta$, positive near zero and vanishing on $[\delta,1]$. Replace $a$ by $a+\epsilon\eta$ with $\epsilon>0$. On the strip the density numerator varies uniformly by $O(\epsilon)$; off the strip it agrees with the old one. Thus the change is feasible for small $\epsilon$. It increases the denominator on an open set since $b(0)>0$, and never decreases it. Renormalize the factors as in Section~1. For equal factors, perturb both by the same function. The affected set is now the union of the two axis strips and the same uniform argument applies by symmetry. The independence copula, if adjoined, can be improved by any of the negative-rho examples.
\end{proof}

\begin{pro}[Reduction to rational polynomials]\label{dense}
The infimum over $\F_-$ equals the infimum over copulas with rational $\lambda>0$, strictly decreasing rational-coefficient polynomial generators $f,g$, and strictly positive density on the closed square. The same statement holds in the symmetric class.
\end{pro}
\begin{proof}
We proceed in five steps: (1) apply the affine shift and reduce to local elasticity variables, (2) express the density numerator in terms of these variables, (3) prove strict positivity under the shift, (4) approximate the shifted factors by rational polynomials, and (5) verify that the density numerator remains strictly positive after approximation.

\textbf{Step 1: The affine shift and local variables.}
Let \(C\in\F_-\) be generated by nonnegative, nonincreasing factors \(a,b\in C^1([0,1])\) vanishing at \(1\) with \(a(0)b(0)>0\). For \(0<e<1\), define the affine map
\[
 w(u)=e+(1-e)u,\qquad u\in[0,1].
\]
Then \(w(1)=1\), \(w(u)\in[e,1]\) with \(w(u)\ge u\) for all \(u\in[0,1]\), and \(w'(u)=1-e\in(0,1)\). Replacing \(a\) by \(\widetilde a(u)=a(w(u))\) yields a nonnegative, nonincreasing factor in \(C^1([0,1])\) vanishing at \(1\) (and satisfying \(\widetilde a(0)=a(e)>0\) for all sufficiently small \(e>0\), by continuity of \(a\) at \(0\)).

For any point \((u,v)\in[0,1]^2\), set
\[
 z=a(u)b(v),\qquad k=-ua'(u),\qquad l=-vb'(v).
\]
Since \(a,b\ge0\) are nonincreasing on \([0,1]\), we have \(z\ge0\) and \(k,l\ge0\) throughout \([0,1]^2\). Recall from \eqref{density} that the density numerator is
\[
 P=(1+ab)(1+A_aA_b)-2uv\,a'b',
\]
where \(A_a=a-ua'\) and \(A_b=b-vb'\).

\textbf{Step 2: The density numerator in local variables.}
By the definitions \(k=-ua'\) and \(l=-vb'\), we have directly
\[
 A_a=a-ua'=a+k,
 \qquad
 A_b=b-vb'=b+l,
\]
and
\[
 uv\,a'b'=(-ua')(-vb')=kl,
\]
without dividing by \(u\) or \(v\), so these relations hold on the entire closed square \([0,1]^2\). Substituting them together with \(z=ab\) into \eqref{density} gives
\[
 P=(1+z)\bigl(1+(a+k)(b+l)\bigr)-2kl.
\]
Expanding \((a+k)(b+l)=z+bk+al+kl\) and collecting terms yields
\[
 P=(1+z)^2+(1+z)(bk+al)+(z-1)kl
\]
for all \((u,v)\in[0,1]^2\).

\textbf{Step 3: Positivity under the shift.}
We compare the point \((u,v)\) for the new factor with the point \((w(u),v)\) for the old one. The elasticity of \(\widetilde a\) at \(u\) is
\[
 \widetilde k = -u\,\widetilde a'(u)
 = -u\,a'(w(u))\,w'(u)
 = \lambda(u)\,k(w(u)),
 \qquad \lambda(u) := \frac{u(1-e)}{w(u)},
\]
where \(k(w(u)) = -w(u)a'(w(u))\) is the old elasticity at \(w(u)\). Since \(w(u) = e + u(1-e) \in [e,1]\) for all \(u\in[0,1]\) and \(e\in(0,1)\), the multiplier satisfies
\[
 0 \le \lambda(u) = 1 - \frac{e}{w(u)} \le 1 - e < 1 \qquad \text{for all } u\in[0,1],
\]
and hence \(1 - \lambda(u) = \frac{e}{w(u)} \ge e > 0\).

The numerator \(P\) is affine in \(k\). At the two reference values \(k=0\) and \(k=k(w(u))\):
\begin{itemize}
\item At \(k=0\),
\[
 P|_{k=0} = (1+z)^2 + (1+z)al > 0,
\]
since \(z = ab \ge 0\), \(a \ge 0\), and \(l \ge 0\).
\item At \(k=k(w(u))\), we have \(P|_{k=k(w(u))} \ge 0\), because the old pair \((a,b)\) generates a copula, so its density numerator is nonnegative.
\end{itemize}
Since \(P\) is affine in \(k\) and \(\widetilde k = (1-\lambda(u))\cdot 0 + \lambda(u)\,k(w(u))\), it follows that
\[
 P|_{k=\widetilde k}
 = \big(1-\lambda(u)\big) P|_{k=0} + \lambda(u)\, P|_{k=k(w(u))}
 \ge \frac{e}{w(u)}\, P|_{k=0} > 0.
\]

Applying the same shift to \(b\) in the already-shifted pair \((\widetilde a, b)\) preserves symmetry and yields \(P > 0\) for \((\widetilde a, \widetilde b)\). As \(e\downarrow 0\), \(w(u)\to u\) uniformly, so the shifted factors converge to the originals in \(C^1\) on compact subsets of \((0,1)\).

\textbf{Step 4: Rational polynomial approximation.}
For each shifted factor \(\widetilde a\), approximate \(-\widetilde a'\ge0\) uniformly by a polynomial \(p\) with rational coefficients and \(p>0\) on \([0,1]\); for instance, use Bernstein approximation and replace the finitely many coefficients by strictly positive rationals, patching with a partition of unity if necessary. Define
\[
 \widehat a(u)=\int_u^1 p(t)\dd t.
\]
Then \(\widehat a\) is a rational-coefficient polynomial, strictly decreasing on \([0,1]\), with \(\widehat a(1)=0\) and \(\widehat a(0)>0\). Moreover, \(\widehat a'=-p\), so \(\widehat a\) is arbitrarily close to \(\widetilde a\) in \(C^1\) when \(p\) approximates \(-\widetilde a'\) uniformly. Apply the same construction to \(b\), taking identical approximations when symmetry is required.

\textbf{Step 5: Preservation of the density sign.}
The numerator \(P\) in \eqref{density} is a continuous function of \((a,a',b,b')\) in the supremum norm. Since \(P>0\) on the closed square for the shifted pair, and since \((\widehat a,\widehat b)\to(\widetilde a,\widetilde b)\) in \(C^1\), the corresponding numerator \(\widehat P\) remains strictly positive for all sufficiently small approximation errors. Normalizing by \(\widehat a(0)\) and \(\widehat b(0)\) gives the required rational data. Uniform convergence of the copulas yields convergence of Spearman's rho by dominated convergence.
\end{proof}

Combining Theorems~\ref{lower}, \ref{upper} and \ref{improve} gives
\[
 \boxed{-0.91391<\rho_*<-0.75430,\qquad \rho_*\ \text{is not attained in }\F_-.}
\]
The rational inequalities in the two theorems are stronger than the rounded endpoints. In particular the same rounded bracket holds for the infimum restricted to equal factors. The results do not establish equality of the symmetric and asymmetric infima.

Every minimizing sequence has a uniformly convergent subsequence of copulas; every such limit minimizes $\rho$ on the uniform closure of $\F_-$. By Theorem~\ref{improve}, it has no representation in the original finite $C^1$ class. For any sequence whose rho tends to $\rho_*$, Corollary~\ref{departure} and Theorem~\ref{upper} also give
\[
 \liminf C_{uv}(1,1)\ \ge\ 1-
 \left(\frac{3-\Delta_0}{3+\Delta_0}\right)^2>0.06,\qquad
 \Delta_0=\rho_0+0.75430 .
\]
This is a statement about the densities of the approximating copulas. Uniform convergence need not preserve corner derivatives. Identifying a minimizing copula in the closure and computing its $\rho$ would determine the unrestricted sharp constant.


\appendix
\section{Computer-assisted certificate script}
\label{app:certificate}

The following Python script rigorously verifies the sign tests and computes the upper bounds for the rational example presented in Section \ref{sec:low-rho}. The script uses exact integer and rational arithmetic via the \texttt{fractions} module; no floating-point operations are used in any of the checks.

\begin{lstlisting}[caption={The \texttt{certificate.py} script.}]
#!/usr/bin/env python3
"""Exact certificate for the smooth rational example.

Python 3 standard library only.
Run: python3 certificate.py
All sign tests, rounding operations and sums use integers or Fractions.
Floating-point output is for readability only and is never used in a test.
"""

from fractions import Fraction as F
from math import comb
from time import monotonic


def add(p, q):
    n = max(len(p), len(q))
    return [
        (p[i] if i < len(p) else F(0)) + (q[i] if i < len(q) else F(0))
        for i in range(n)
    ]


def scale(p, c):
    return [c * t for t in p]


def mul(p, q):
    out = [F(0)] * (len(p) + len(q) - 1)
    for i, t in enumerate(p):
        for j, s in enumerate(q):
            out[i + j] += t * s
    return out


def derivative(p):
    return [i * p[i] for i in range(1, len(p))]


def evaluate(p, x):
    result = F(0)
    for coefficient in reversed(p):
        result = result * x + coefficient
    return result


def bernstein_to_power(coefficients):
    n = len(coefficients) - 1
    out = [F(0)] * (n + 1)
    for j, c in enumerate(coefficients):
        for k in range(n - j + 1):
            out[j + k] += c * comb(n, j) * comb(n - j, k) * (-1) ** k
    return out


def power_to_bernstein(p, degree):
    return [
        sum(
            (
                p[k] * F(comb(i, k), comb(degree, k))
                for k in range(min(i + 1, len(p)))
            ),
            F(0),
        )
        for i in range(degree + 1)
    ]


def density_matrix(A, W, K, degree):
    B = add(A, K)
    terms = [
        (1, mul(W, W)),
        (1, mul(W, A)),
        (1, mul(W, B)),
        (1, mul(A, B)),
        (-2, mul(W, K)),
    ]
    coefficients = [(sign, power_to_bernstein(p, degree)) for sign, p in terms]
    return [
        [sum((sign * p[i] * p[j] for sign, p in coefficients), F(0)) for j in range(degree + 1)]
        for i in range(degree + 1)
    ]


def split_line(p):
    row = list(p)
    left, right = [row[0]], [row[-1]]
    while len(row) > 1:
        row = [(row[i] + row[i + 1]) / 2 for i in range(len(row) - 1)]
        left.append(row[0])
        right.append(row[-1])
    return left, right[::-1]


def split_square(matrix):
    left, right = [], []
    for row in matrix:
        lo, hi = split_line(row)
        left.append(lo)
        right.append(hi)
    children = []
    for part in (left, right):
        low, high = [], []
        for col in zip(*part):
            lo, hi = split_line(col)
            low.append(lo)
            high.append(hi)
        children.extend(
            [[list(row) for row in zip(*low)], [list(row) for row in zip(*high)]]
        )
    return children


def certify(matrix, threshold, strict, max_depth):
    stack = [(matrix, 0)]
    terminal, deepest, least = 0, 0, None
    while stack:
        coefficients, depth = stack.pop()
        minimum = min(min(row) for row in coefficients)
        passes = minimum > threshold if strict else minimum >= threshold
        if passes:
            terminal += 1
            deepest = max(deepest, depth)
            least = minimum if least is None else min(least, minimum)
        else:
            if depth >= max_depth:
                raise AssertionError(f"Sign test failed at depth {depth}: {minimum}")
            stack.extend((child, depth + 1) for child in split_square(coefficients))
    return terminal, deepest, least


def upper_sum(scaled_generator, N, M=10**7):
    """Use sqrt(-theta)*f, whose value at zero need not equal one."""
    rounded = []
    for i in range(1, N + 1):
        value = M * scaled_generator(F(i, N))
        rounded.append(value.numerator // value.denominator)
    total, M2, M3, N2 = 0, M * M, M * M * M, N * N
    # The factors are identical, so use the symmetry of the square grid.
    for i in range(1, N + 1):
        gi = rounded[i - 1]
        numerator_i = i * M3
        for j in range(1, i):
            denominator = N2 * (M2 + gi * rounded[j - 1])
            numerator = numerator_i * j
            total += 2 * ((numerator + denominator - 1) // denominator)
        denominator = N2 * (M2 + gi * gi)
        numerator = numerator_i * i
        total += (numerator + denominator - 1) // denominator
    return -3 + F(12 * total, M * N2)


def main():
    started = monotonic()

    # The smooth rational example
    c = [134021, 115065, 95075, 79680, 55282, 37016, 25038, 8179, 0]
    A = bernstein_to_power([F(x, 100000) for x in c])
    K = add(A, [F(0)] + scale(derivative(A), -1))
    leaves, depth, minimum = certify(
        density_matrix(A, [F(0), F(1)], K, 16), F(0), False, 6
    )
    assert (leaves, depth) == (94, 6)
    print(
        f"Rational example: {leaves} terminal rectangles, depth {depth}; "
        "all Bernstein coefficients >= 0.",
        flush=True,
    )

    epsilon = F(1, 100000)

    def h(u):
        w = epsilon + (1 - epsilon) * u
        return evaluate(A, w) / w

    A_epsilon = evaluate(A, epsilon)
    kappa = A_epsilon / epsilon
    theta = -(kappa**2)

    def f_normalized(u):
        w = epsilon + (1 - epsilon) * u
        return evaluate(A, w) / (A_epsilon * (1 + 99999 * u))

    g_normalized = f_normalized
    assert f_normalized(F(0)) == g_normalized(F(0)) == 1
    assert f_normalized(F(1)) == g_normalized(F(1)) == 0

    # Coefficientwise polynomial identity:
    # kappa*w(u) == A(epsilon)*(1+99999*u).
    # It proves h(u)=kappa*f_normalized(u) for all u in [0,1].
    assert scale([epsilon, 1 - epsilon], kappa) == scale([F(1), F(99999)], A_epsilon)
    assert all(c[j] > c[j + 1] for j in range(8)) and c[-1] == 0
    assert h(F(0)) == kappa and theta < 0
    print("Rational normalization: f(0)=g(0)=1; f(1)=g(1)=0 exactly.", flush=True)
    print(
        "Exact identity h(u)=kappa*f(u) and theta=-kappa^2 verified; "
        "the copula is unchanged.",
        flush=True,
    )
    print(
        f"Auxiliary h(0)=kappa approximately {float(kappa):.9f}; "
        f"theta approximately {float(theta):.6f}.",
        flush=True,
    )

    upper = upper_sum(lambda u: kappa * f_normalized(u), 8192)
    assert upper == F(-126551698560681, 167772160000000)
    print(f"Rational rho upper bound: {upper} = {float(upper):.12f}", flush=True)

    # Universal lower endpoint (from Section 7)
    s = F(7, 12)
    alpha, beta = (1 + s) / s, (1 - s) ** (-3)
    radius = s / (alpha + beta)
    lower = -1 + 4 * radius - 6 * alpha**2 * radius**2
    assert lower == F(-4593147809, 5025836184)
    assert (alpha + 2 * beta) * radius > 1
    assert alpha**2 * radius / 2 < F(1, 6)
    print(f"Universal lower endpoint (strict): {lower} = {float(lower):.12f}")
    print(
        "Equality in the lower estimate is impossible: the third "
        "quadratic contact is > 1 and the remaining two violate the moment bound."
    )
    print("All exact checks passed.")
    print(f"Elapsed time: {monotonic() - started:.1f} seconds.")


if __name__ == "__main__":
    main()
\end{lstlisting}


\section{Ethical Statement}


\begin{itemize}
\item {\bf Ethical Approval:} Not applicable. This research is a theoretical and numerical study and does not involve human participants, animal subjects, identifiable personal data, or biological materials requiring ethics committee approval.

\item {\bf Ethical Responsibilities of Authors:} The authors confirm that this manuscript represents original work that has not been published previously and is not under consideration for publication elsewhere. All analytical derivations, numerical methods, and computational results presented are accurate, reproducible, and reported honestly without fabrication, falsification, or selective manipulation. All relevant prior literature and foundational contributions have been appropriately cited, and authorship is limited to those who have made substantial contributions to the conception, design, mathematical analysis, numerical implementation, or interpretation of the study.

\item {\bf Competing Interests:} The authors declare that they have no competing financial or non-financial interests that could have influenced the work reported in this paper. 

\item {\bf Funding:} The authors declare that no funds, grants, or other support were received during the preparation of this manuscript.


\end{itemize}


\end{document}